\documentclass[sigconf]{acmart}

\usepackage[utf8]{inputenc}
\usepackage{amsmath, amsfonts}
\usepackage{amsthm}
\usepackage{bm}
\usepackage{booktabs}
\usepackage{hyperref}
\usepackage[table]{xcolor}
\usepackage{soul}
\usepackage{graphicx}
\usepackage{adjustbox}
\usepackage{subcaption}
\usepackage{enumitem}

\usepackage{xfp}
\usepackage{tikz}
\usetikzlibrary{arrows.meta,positioning,decorations.markings}

\usepackage{algorithm}
\usepackage{algpseudocode}
\usepackage{array}

\usepackage{multirow}

\newtheorem{proposition}{Proposition}

\newenvironment{ldescription}[1]
  {\begin{list}{}
   {\renewcommand\makelabel[1]{##1\hfill}
   \settowidth\labelwidth{\makelabel{#1}}
   \setlength\leftmargin{\labelwidth}
   \addtolength\leftmargin{\labelsep}}}
  {\end{list}}

  {\list{}{\leftmargin=0.6in\rightmargin=0.6in}\item[]}%
  {\endlist}

\definecolor{lightblue}{rgb}{0.522, 0.690, 0.604}

\AtBeginDocument{%
  }

\setcopyright{none}
\renewcommand\footnotetextcopyrightpermission[1]{}

\begin{document}
\allowdisplaybreaks

\title{Actively Managed Carbon Provenance for Battery Energy Storage}

\author{Gejia Zhang}
\affiliation{%
  \department{Department of Industrial and Systems Engineering}
  \institution{Rutgers University -- New Brunswick}
  \city{Piscataway}
  \country{United States}
}
\email{gejia.zhang@rutgers.edu}

\author{Robert Mieth}
\affiliation{%
  \department{Department of Industrial and Systems Engineering}
  \institution{Rutgers University -- New Brunswick}
  \city{Piscataway}
  \country{United States}
}
\email{robert.mieth@rutgers.edu}

\begin{abstract}
Demand-side carbon accounting allocates emissions from electricity generation to consumers.
The presence of battery storage complicates this allocation because it charges from time-varying power mixtures of generation sources and later discharges physically indistinguishable electricity. 
Typically, the carbon intensity of this discharge is accounted as the perfect mixture of the carbon intensity of charging power.
In this paper, we argue that battery storage has some degree of freedom to actively manage the carbon composition associated with its physical energy discharge.
To explore this opportunity, we formulate a mathematical model that tracks generator contributions to stored energy and manages their allocation to discharged energy under market-based and carbon-myopic generation dispatch, network flows, and battery operation. 
Using this model, we define a set of carbon accounting rules and analyze their impact on system-wide and per-battery performance metrics.
We conduct numerical experiments on modified IEEE $6$-bus and $118$-bus test systems.
Our results indicate that without altering physical dispatch and power flow, actively managed battery carbon accounting can meaningfully affect certifiable carbon intensity for consumed energy which, in turn, can support demand-side and system-wide carbon goals, and provide an additional profit stream for battery storage.
\end{abstract}


\maketitle

\section{Introduction}\label{sec:intro}

Direct $\text{CO}_{2}$ emissions from fossil-fuel electricity generation are released when fuel is burned at generating units.
Accordingly, many emission-reduction and sustainability efforts have focused on investments and policies at the supply side.
\cite{chen2010expansion,fischer2008mitigation}. 
For example, incentivizing low-emission technologies through carbon taxes or emissions trading that increase the relative cost of carbon-intensive electricity generation \cite{jiang2026consumer}. 
Under the Greenhouse Gas Protocol, these direct emissions constitute Scope~$1$ emissions for entities that own or control the generating units \cite{ghg2004scope1,chen2024carbon}.
However, electricity generation is driven by demand, and changes in when and where consumers require electricity affect generator dispatch and, as a result, emissions.
Scope~$2$ carbon accounting makes this connection explicit and attributes emissions to electricity consumption \cite{ghg2015scope2,chen2024carbon}.
Such attribution can be the basis for consumer-side incentives to modify consumption patterns based on the carbon intensity of electricity supply.
Empirical evidence from consumer surveys and voluntary green electricity programs indicates that some consumers are willing to pay more for renewable or lower emission electricity \cite{roe2002us, kotchen2007private, liebe2021large, ahmed2025evaluating}. Earlier work in carbon-free computing examined how electricity prices tied to the generation mix could shift data center workloads toward locations with greater renewable availability \cite{liu2011greening}. More recent modeling shows that incorporating such preferences into electricity supply and demand decisions can alter consumption and generator output such that physical carbon emissions are reduced \cite{jiang2026consumer}.
Consistent with this mechanism, the design of voluntary low-carbon electricity procurement can also affect system emissions as matching procurement to hourly demand has been shown to achieve emissions reductions \cite{xu2024system}.

Energy storage, and particularly battery energy storage systems (BESSs) do not fit cleanly into either a generator- or consumer-focused carbon accounting perspective, because 
they consume electricity when charging and supply electricity when discharging, thus linking emissions attribution across time \cite{chen2024carbon}. 
This complicates establishing a clear connection between emission sources at generation sites and emission attribution at consumption sites.
In particular, BESS carbon accounting allows for a \textit{choice} of how the energy inventory and its attributed emissions during charging times is assigned to subsequent discharge times and the retained BESS inventory. 
As a result, this choice provides a degree of freedom in allocating emissions to consumers (subject to inventory balance) even when physical operation and generation emissions remains fixed. 
While prior work has explored flexibility in allocating renewable energy certificates and other carbon offsets to electricity-consuming services \cite{deng2012adaptive}, the implications of BESS carbon accounting choices for nodal and system-wide carbon intensities remain understudied, particularly in the context of time-resolved carbon-free electricity matching. The relevance of this research gap is also recognized in industry guidance such as the \textit{EnergyTag Granular Certificate Scheme Standard}, which identifies alternative storage-attribute allocation methods and calls for further investigation of their consequences \cite{energytag2024granular}.
To this end, we derive a model to track and actively manage the carbon inventory of BESS under various rules and objectives, without altering dispatch and power flow decisions derived from
physical grid and/or market operations.

Physical power flows on transmission lines between generators and consumers are a natural basis for linking generation emissions with consumer-side carbon accounting \cite{chen2024carbon}. 
Power flow tracing methods allocate individual generators' contributions to loads and line flows, providing a methodological basis for attributing the associated emissions  \cite{bialek1996tracing,kirschen1997contributions}. 
An earlier formulation in \cite{kang2012carbon} represented generation emissions as virtual flows associated superimposed on power flows. 
Subsequent studies developed network models that allocate these emissions to consumers using \textit{nodal carbon intensity} (NCI), i.e., the emissions attributed to one unit of power supplied at each node in the network \cite{li2013carbon, kang2015carbon}. 
Later work internalized the carbon flow relationships into power system optimization~\cite{chen2024carbon}.

For BESS, a detailed accounting of carbon provenance through charging, energy inventory evolution, and discharge makes it possible to distinguish the generator contributions assigned to discharged electricity and those retained for later use. 
However, such detailed accounting is usually not considered. 
Existing carbon-flow studies such as \cite{chen2024carbon} employ a ``water tank'' storage model that links BESS carbon accounting to network power flows by tracking stored energy and its aggregate carbon content. However, this approach does not retain generator-specific inventory components and assumes perfect mixing, such that discharged energy reflects a proportional blend of the carbon intensities associated with prior charging periods.
The recent work in \cite{chen2024contributions} highlights that generator-specific power flow tracing does allow for distinguishing individual generators' contributions to NCI, but does not track these contributions through BESS inventories over time. 
Further related work examines adjustable carbon responsibility and dynamic carbon flow tracking with optimized storage scheduling \cite{zou2025adjustable,wang2026dynamic}, as well as storage-assisted matching of ``green'' electricity attributes for industrial users \cite{chang2026storage}.
These proposals, however, go beyond carbon accounting and alter \textit{physical} charging and discharging to achieve carbon-aware consumption goals.  

Carbon-aware dispatch and market designs face implementation challenges involving data, infrastructure, and market arrangements \cite{chen2024towards} and cannot be expected to be implemented in the foreseeable future.
This motivates examining accounting choices that can be applied to an existing operating schedule.
We address this gap in this paper by (i) linking generator-specific BESS inventories to network flow tracing, and (ii) treating the source composition assigned to \textit{fixed} BESS discharge as an accounting decision. 
Charging adds source components according to the mixture at the BESS location in the network, and each withdrawal (discharging) reduces the corresponding inventory available for later use. To evaluate this accounting flexibility, we first determine the physical dispatch and hold it fixed. Under the fixed schedule, the inventory balances can allow different generator mixes to be assigned to the same discharge.
We then describe and analyze a variety of rules representing different accounting priorities, and evaluate their effects on NCI and the remaining BESS carbon inventory within the same physical schedule.
As a result, our model can help inform an analysis of local and system-wide impacts of BESS carbon accounting rules.

We argue that this accounting flexibility could provide services for consumers who value electricity with lower attributed emissions without requiring changes to the system operator's dispatch decisions. If consumers compensate BESS owners for such services, the additional revenue could improve storage profitability and encourage further investments in BESS. 
This, in turn, could then further support renewable integration and reduced generation-side emissions where its operation enables renewable electricity to displace fossil-fuel generation \cite{xu2024system, peng2023heterogeneous, he2018intertemporal}.

In the following, we first present a model of physical power system operations (Section~\ref{sec:operations_model}) before describing the source-tracked carbon accounting model and the studied system-informed rules in Section~\ref{sec:policy}. The case study in Section~\ref{sec:case_study} analyses the proposed approach on the illustrative 6-bus and the IEEE 118-bus power system testbeds.

\section{Operations model}\label{sec:operations_model}
We capture the daily operations of a power system via a multi-period linearized (DC) optimal power flow (DCOPF) model, which is the basis for fundamental generator dispatch decisions in most power systems and electricity markets.
We consider a transmission network defined by a set of nodes (or buses) $\mathcal{N}$ indexed by $i$ and a set of lines $\mathcal{L}$ defined as the set of tuples of their origin and destination nodes $(i,j)$, with $i\not =j,\ i,j\in\mathcal{N}$, of each line. 
Lines are also indexed as $\ell$ for ease of notation.
The network hosts a set of generators $\mathcal{G}$ indexed by $g$ and a set of BESSs $\mathcal{B}$ indexed by $b$. 
Each generator is characterized by its marginal cost of production $c_{g}^{\text{G}}$ and a fixed carbon emission factor $w_g^{\text{G}}$. For renewable generations, typically, $c_{g}^{\text{G}}=0$ and $w_g^{\text{G}}=0$.
BESS marginal cost for charging and discharging $c_{b}^{\text{B,c}}$, $c_{b}^{\text{B,d}}$ reflect degradation cost and (usually near-zero) marginal cost of operations.

The modeled operating horizon is captured by the set $\mathcal{T}$ of operating intervals of length $\Delta t$ (e.g., one hour) indexed by $t$. 
The DCOPF minimizes the cost of generation across all $t\in\mathcal{T}$ without taking into account the generator emissions, as is current industry practice:
\begin{subequations}
\begin{align}
\min \quad 
    & \sum_{t\in\mathcal{T}}\Delta t\left[\sum_{g\in\mathcal{G}}c_{g}^{\text{G}}p^{\text{G}}_{g,t}+\sum_{b\in\mathcal{B}}\left(c_{b}^{\text{B,c}}p^{\text{B,c}}_{b,t}+c_{b}^{\text{B,d}}p^{\text{B,d}}_{b,t}\right)\right] \hspace{-3cm}&&
    \label{eq:dc_opf_objective} \\
\text{s.t.} \quad 
    &\sum_{\ell\in\mathcal{L}_{i,t}^{+}} f_{\ell, t} - \sum_{\ell\in\mathcal{L}_{i,t}^{-}} f_{\ell, t} = \sum_{g\in\mathcal{G}_{i}} p_{g,t}^{\text{G}} + \sum_{b\in\mathcal{B}_{i}}\left(p_{b,t}^{\text{B,d}}-p_{b,t}^{\text{B,c}}\right)-d_{i,t}, \hspace{-5cm}&& \nonumber \\ 
    & && \forall t,i\label{eq:node_flow_io_balance}\\
    &f_{\ell} = B_{\ell}\left( \theta_{i,t}-\theta_{j,t} \right),  &&\forall t, \ell = (i, j) \label{eq:dcopf_branch_flow} \\
    & - F_{\ell} \leq f_{\ell} \leq F_{\ell}, && \forall t, \ell  \label{eq:line_limit}\\
    &\theta_{r,t} = 0 && \label{eq:slack_node_index}\\
    &P_{g,t}^{\text{G},\min} \leq p_{g,t}^{\text{G}} \leq P_{g,t}^{\text{G},\max}, && \forall t,g \label{eq:gen_limit}\\
    &-\Delta P_{g}^{\text{G}} \leq p_{g,t}^{\text{G}} - p_{g,t-1}^{\text{G}} \leq \Delta P_{g}^{\text{G}}, && \forall t \in \mathcal{T}\backslash \{1\}, g \label{eq:ramp_limit}\\
    &0 \leq p^{\text{B,c}}_{b,t} \leq P^{\text{B,c}}_{b}u_{b,t}, && \forall t, b \label{eq:bess_charge_status}\\
    &0 \leq p^{\text{B,d}}_{b,t} \leq P^{\text{B,d}}_{b}(1-u_{b,t}),  && \forall b \label{eq:bess_discharge_status}\\
    &u_{b,t} \in \{0, 1\}, && \forall t, b\label{eq:bess_dc_mode}\\
    &\text{e}_{b,t} = \text{e}_{b,t-1} + \Delta t \left( \eta_{b}^{\text{B,c}}p_{b,t}^{\text{B,c}} - \frac{p_{b,t}^{\text{B,d}}}{\eta_{b}^{\text{B,d}}} \right), && \forall t, b \label{eq:bess_soc}\\
    &e_{b,T} = e_{b,T}^{\text{tar}}, && \forall b \label{eq:bess_tar}\\
    &E_b^{\min} \leq e_{b,t} \leq E_b^{\max}, && \forall t,b. \label{eq:bess_inv_energy_limit}
\end{align}%
\label{eq:dcopf}%
\end{subequations}%
Eq.~\eqref{eq:node_flow_io_balance} enforces a balance of net-supply (given by generator production $p_{g,t}^{\rm G}$, BESS charging/discharging $p_{b,t}^{\rm B,c}$/$p_{b,t}^{\rm B,d}$, and network flows $f_{\ell,t}$) and demand $d_{i,t}$ at each node $i\in\mathcal{N}$. 
Here, $\mathcal{L}_{i,t}^{+}$
($\mathcal{L}_{i,t}^{-}$) is the set of lines to which node $i$ is the origin (destination).
Eq.~\eqref{eq:dcopf_branch_flow} gives the linearized DC power flow relation for each line $\ell=(i,j)$ through the relationship of the voltage angles $\theta_{i,t}$, $\theta_{j,t}$ at its terminal nodes and its reactance $B_\ell$.
Eqs.~\eqref{eq:line_limit} and \eqref{eq:slack_node_index} enforce the line flow limit $F_{\ell}$ in both directions and fix the voltage angle of reference node $r\in\mathcal{N}$. 
Eqs.~\eqref{eq:gen_limit} and \eqref{eq:ramp_limit} limit generator production to available capacity and ramping limits. 
We note that we model capacity limits $P_{g,t}^{\rm min}$ and $P_{g,t}^{\rm max}$ dependent on time $t$ to account for potential prior unit commitment decisions and to model renewable availability. 

Eqs.~\eqref{eq:bess_charge_status} and \eqref{eq:bess_discharge_status} define the BESS charging and discharging power limits using binary auxiliary variable $u_{b,t}$ as given in Eq.~\eqref{eq:bess_dc_mode}. 
The binary variable is $u_{b,t} = 1$ if the BESS charges ($u_{b,t} = 0$ otherwise) and prevents optimal solutions where both $p^{\text{B,d}}_{b,t}$ and $p^{\text{B,c}}_{b,t}$ are non-zero, which leads to non-physical model solutions.
Eq.~\eqref{eq:bess_soc} is the dynamic BESS energy inventory balance. We model charging and discharging loss through charging and discharging efficiency coefficients $\eta_{b}^{\text{B,c}}$, $\eta_{b}^{\text{B,d}}$, but assume no standing loss, which is negligible for the modeled time scale.
Finally, Eqs.~\eqref{eq:bess_tar} and \eqref{eq:bess_inv_energy_limit} impose a terminal energy target at the final operating interval $T$ and limit the stored energy for each BESS, respectively.

Problem \eqref{eq:dcopf} is a mixed-integer linear program with a moderate number of binary variables that scales with the number of BESS and time intervals in the modeled operating horizon. 
It can be solved efficiently and at scale with off-the-shelf solvers.
For the following discussions, we write the optimal solution of \eqref{eq:dcopf} as:
\begin{equation}\label{eq:optimal_stage1_var_set}
    \left\{e_{b,t}^{\star}, f_{\ell,t}^{\star}, p_{b,t}^{\text{B,c}\star}, p_{b,t}^{\text{B,d}\star}, p_{g,t}^{\text{G}\star}, u_{b,t}^{\star}\right\}, \forall b\in\mathcal{B}, \ell\in\mathcal{L}, g\in\mathcal{G}, t\in\mathcal{T},
\end{equation}
and treat these values as fixed parameters. We note that the structure of \eqref{eq:dcopf} allows for non-unique optimal solutions in theory. However, this is rare in practice and not relevant for our analysis in this paper. The collection in \eqref{eq:optimal_stage1_var_set} can be read as \textit{an} optimal solution.

\section{Carbon Accounting}
\label{sec:policy}

Carbon emissions originate at generators, whose individual contribution to serving nodal load and to the power flows on the network vary with load patterns and renewable availability.
To relate generator carbon emissions and nodal demand, we use the method from \cite{chen2024contributions} and compute the contribution of each generator to power flows and power withdrawals and attribute their respective carbon intensity to these components.
We then extend the approach from \cite{chen2024contributions} and use the resulting source-tracked power flows and withdrawals to create a source-tracked carbon inventory for the energy stored in each BESS by aggregating the per-generator components that contribute to BESS charging.
During BESS discharging, in turn, we can then actively manage the carbon intensity of the discharging power and the remaining carbon inventory. We highlight that this management of carbon provenance is an \textit{ex-post} accounting and does not alter the physical charging or discharging $p_{b,t}^{\rm B,c\star}$, $p_{b,t}^{\rm B,d\star}$.

Section~\ref{ssec:source-tracked_carbin_accounting} below first defines the necessary carbon accounting formalism. 
Sections~\ref{sssec:fixed_policy} and \ref{ssec:optimized_accounting_policies} then introduce ``local'' and ``system-informed'' optimized BESS carbon accounting rules.

\subsection{Source-tracked carbon accounting}
\label{ssec:source-tracked_carbin_accounting}
To construct a virtual carbon accounting representation, we first compute the proportion of the contribution of each generator to the power flows in the network. They will be the basis for associating carbon information with the power flows and withdrawals. Moving forward we will refer to all quantities that retain their generator contribution (indicated through index $g$) as \textit{source-tracked}.

Determining these proportions requires identifying the sending and receiving nodes of every \textit{realized} line flow $f_{\ell,t}^{\star}$, which may not coincide with a line's defined origin and destination nodes.
Unlike the nodal power balance relationship in \eqref{eq:node_flow_io_balance}, in which the sign of a line flow~$f_{\ell,t}$ is sufficient to represent its direction, generator source tracing must also associate each line flow with the source composition of its sending node. 
We therefore re-orient each line flow $f_{\ell,t}^{\star}$ from the operations model and use its positive magnitude so that incoming flows contribute to the nodal mixture, while outgoing flows carry the resulting generator source proportions away from the node. 
To this end, we first define an augmented, bidirectional set of line indices $\mathcal{L}'$ that contains all line tuples $(i,j)$ and the tuples of their reversed connections $(j,i)$, i.e., $\mathcal{L}' \coloneq \mathcal{L}\cup\{(j,i) \mid (i,j)\in\mathcal{L}\}$.
We now define the positive realized directed flow from node $i$ to $j$: 
\begin{equation*}
\tilde{f}_{\ell'=(i,j),t}^{\star}=\max\{f_{\ell=(i,j),t}^{\star},0\}, \quad \tilde{f}_{\ell'=(j,i),t}^{\star}=\max\{-f_{\ell=(i,j),t}^{\star},0\}.
\end{equation*}

Next, we extend the proportional allocation assumption from~\cite{chen2024contributions} (Assumption $2.1$) to incorporate BESS charging and discharging:
For any node, the generator source proportions of its inflow mixture are assigned identically to every nodal outflow. Energy charged into a BESS inherits the generator source composition of the mixture at its connection node. 
The exact source composition of energy discharged by a pre-defined accounting rules.

To formalize the accounting, let $\pi_{g,i,t}$ denote the proportion of the total power inflow to node $i$ that is attributed to generator $g$. 
Further we write $a_{b,g,t}^{\text{agg}}$ as the total energy that is withdrawn from BESS $b$ during a discharging interval $t$ and that can be tracked to generator $g$ through the BESS inventory and previous charging intervals. 
Note that the fixed operational solution $p_{b,t}^{\text{B,d}\star}$ determines the total withdrawal, but leaves its allocation among generator sources open. 
The source-tracked withdrawal $a_{b,g,t}^{\text{agg}}$ constitutes the accounting degree of freedom and below we develop different rules to assign different generator source compositions to the same physical BESS discharge. 

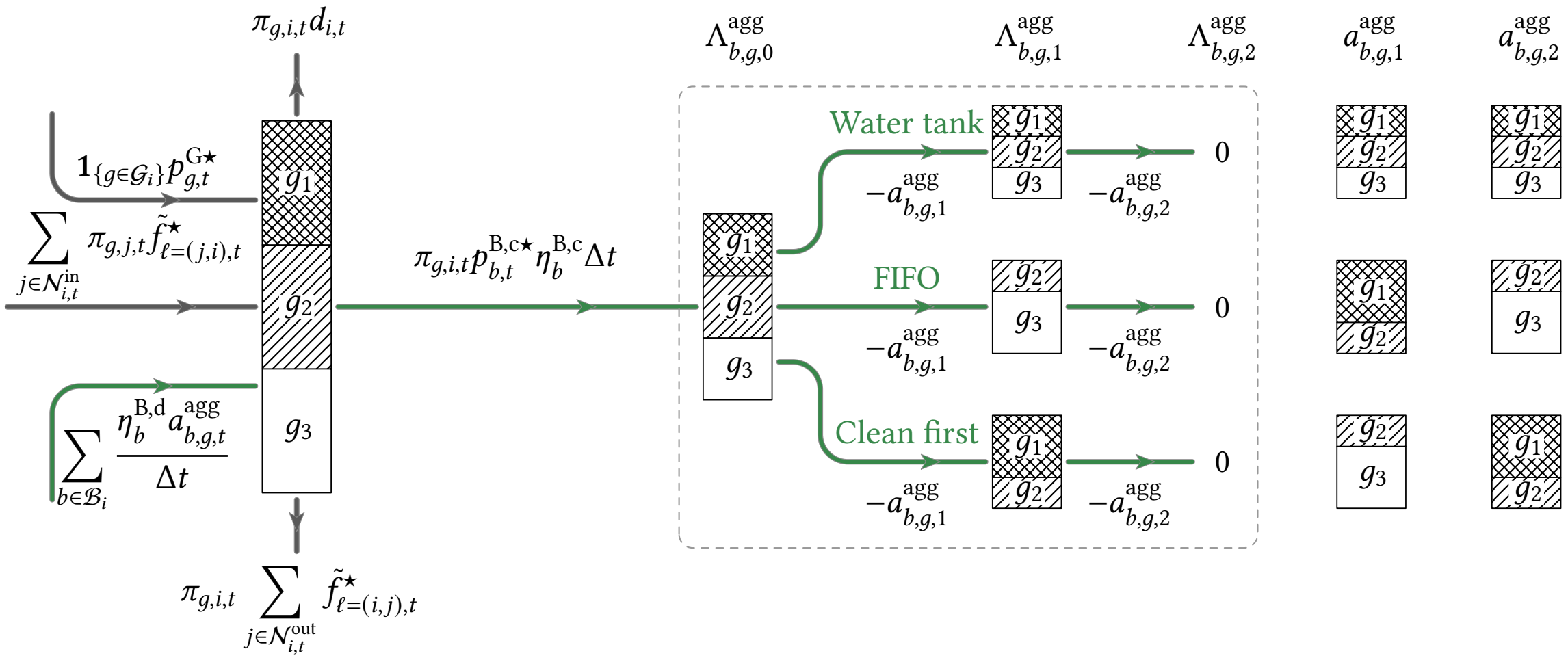
\begin{figure*}[t]
    \centering
    \resizebox{0.9\linewidth}{!}{%
            \usetikzlibrary{patterns,decorations.markings}

\begingroup

\definecolor{policygreen}{HTML}{37884A}

\newcommand{\DiagramFont}{
    \normalfont\rmfamily\fontsize{14pt}{14pt}\selectfont
}

\def\EnergyScale{0.045}
\def\BlockWidth{1.0}

\tikzset{
    coalpattern/.style={
        pattern=crosshatch,
        pattern color=black
    },
    gaspattern/.style={
        pattern=north east lines,
        pattern color=black
    },
    windpattern/.style={
        fill=white
    },
    sourcelabel/.style={
        fill=white,
        draw=none,
        rounded corners=0.5pt,
        inner sep=0.35pt
    },
    inventoryframe/.style={
        draw=black!40,
        line width=0.6pt,
        dash pattern=on 3pt off 3pt,
        rounded corners=2mm
    }
}

\newcommand{\MixPath}[3]{%
    \draw[
        draw=black!45,
        line width=2.3pt,
        rounded corners=4mm
    ] #3;

    \draw[
        draw=#1,
        line width=1.6pt,
        rounded corners=4mm,
        postaction={decorate},
        decoration={
            markings,
            mark=at position #2 with {
                \path[
                    fill=#1,
                    draw=black!45,
                    line width=0.3pt,
                    rounded corners=0pt
                ]
                    (0,0)
                    -- (-2.8mm,1.1mm)
                    -- (-2.1mm,0)
                    -- (-2.8mm,-1.1mm)
                    -- cycle;
            }
        }
    ] #3;
}

\newcommand{\MixStack}[5]{%
    \begingroup

    \pgfmathsetmacro{\StackBottom}{
        #2-\EnergyScale*(#3+#4+#5)/2
    }
    \pgfmathsetmacro{\StackLeft}{
        #1-\BlockWidth/2
    }
    \pgfmathsetmacro{\StackRight}{
        #1+\BlockWidth/2
    }

    \foreach \Amount/\Below/\Pattern/\Source in {
        #5/0/windpattern/3,
        #4/#5/gaspattern/2,
        #3/{#5+#4}/coalpattern/1
    }{%
        \ifdim\Amount pt>0pt
            \pgfmathsetmacro{\SegmentBottom}{
                \StackBottom+\EnergyScale*(\Below)
            }
            \pgfmathsetmacro{\SegmentTop}{
                \SegmentBottom+\EnergyScale*\Amount
            }

            \path[fill=white]
                (\StackLeft,\SegmentBottom)
                rectangle
                (\StackRight,\SegmentTop);

            \path[
                \Pattern,
                draw=black,
                line width=0.5pt
            ]
                (\StackLeft,\SegmentBottom)
                rectangle
                (\StackRight,\SegmentTop);

            \node[sourcelabel]
                at (#1,{(\SegmentBottom+\SegmentTop)/2})
                {$g_{\Source}$};
        \fi
    }

    \endgroup
}

\begin{tikzpicture}[
    x=1cm,
    y=1cm,
    line cap=round,
    line join=round,
    every node/.style={
        font=\DiagramFont
    },
    flowlabel/.style={
        align=center
    },
    policylabel/.style={
        text=policygreen,
        anchor=south
    }
]

\MixPath{black!65}{0.73}{
    (0.65,2.80)
    -- (0.65,1.55)
    -- (3.60,1.55)
}

\MixPath{black!65}{0.76}{
    (0.00,0) -- (3.60,0)
}

\MixPath{policygreen}{0.73}{
    (0.65,-2.80)
    -- (0.65,-1.15)
    -- (3.60,-1.15)
}

\node[flowlabel] at (2.05,2.00) {
    $\mathbf{1}_{\{g\in\mathcal G_i\}}
    p_{g,t}^{\mathrm G\star}$
};

\node[flowlabel] at (1.80,0.7) {
    $\displaystyle
    \sum_{j\in\mathcal N^{\mathrm{in}}_{i,t}}
    \pi_{g,j,t}\tilde f_{\ell=(j,i),t}^{\star}$
};

\node[flowlabel] at (2.00,-2.15) {
    $\displaystyle
    \sum_{b\in\mathcal B_i}
    \frac{
        \eta_b^{\mathrm{B,d}}a_{b,g,t}^{\mathrm{agg}}
    }{\Delta t}$
};

\MixStack{4.20}{0}{40}{40}{40}

\MixPath{black!65}{0.62}{
    (4.20,2.80) -- (4.20,3.65)
}

\node[anchor=south] at (4.20,3.75) {
    $\pi_{g,i,t}d_{i,t}$
};

\MixPath{black!65}{0.62}{
    (4.20,-2.80) -- (4.20,-3.55)
}

\node[anchor=north] at (4.20,-3.65) {
    $\displaystyle
    \pi_{g,i,t}
    \sum_{j\in\mathcal N^{\mathrm{out}}_{i,t}}
    \tilde f_{\ell=(i,j),t}^{\star}$
};

\MixPath{policygreen}{0.72}{
    (4.80,0) -- (10.00,0)
}

\node[flowlabel,anchor=south] at (7.40,0.24) {
    $\pi_{g,i,t}p_{b,t}^{\mathrm{B,c}\star} \eta_b^{\mathrm{B,c}}\Delta t$
};

\begin{scope}[xshift=2.60cm]

\draw[inventoryframe]
    (7.15,-3.50) rectangle (15.55,3.20);

\MixStack{8.00}{0}{20}{20}{20}

\MixPath{policygreen}{0.84}{
    (8.60,0.80)
    -- (9.20,0.80)
    -- (9.20,2.25)
    -- (11.60,2.25)
}

\MixPath{policygreen}{0.75}{
    (8.60,0) -- (11.60,0)
}

\MixPath{policygreen}{0.84}{
    (8.60,-0.80)
    -- (9.20,-0.80)
    -- (9.20,-2.25)
    -- (11.60,-2.25)
}

\foreach \Y/\Policy in {
    2.25/Water tank,
    0/FIFO,
    -2.25/Clean first
}{
    \node[policylabel]
        at (10.42,{\Y+0.15})
        {\Policy};

    \node[anchor=north]
        at (10.42,{\Y-0.20})
        {$-a_{b,g,1}^{\mathrm{agg}}$};

    \MixPath{policygreen}{0.70}{
        (12.80,\Y) -- (14.60,\Y)
    }

    \node[anchor=north]
        at (13.65,{\Y-0.20})
        {$-a_{b,g,2}^{\mathrm{agg}}$};

    \node at (15.00,\Y) {$0$};
}

\MixStack{12.20}{2.25}{10}{10}{10}
\MixStack{12.20}{0}{0}{10}{20}
\MixStack{12.20}{-2.25}{20}{10}{0}

\MixStack{17.20}{2.25}{10}{10}{10}
\MixStack{19.45}{2.25}{10}{10}{10}

\MixStack{17.20}{0}{20}{10}{0}
\MixStack{19.45}{0}{0}{10}{20}

\MixStack{17.20}{-2.25}{0}{10}{20}
\MixStack{19.45}{-2.25}{20}{10}{0}

\node[anchor=south] at (8.00,3.40) {
    $\Lambda_{b,g,0}^{\mathrm{agg}}$
};

\node[anchor=south] at (12.20,3.40) {
    $\Lambda_{b,g,1}^{\mathrm{agg}}$
};

\node[anchor=south] at (15.00,3.40) {
    $\Lambda_{b,g,2}^{\mathrm{agg}}$
};

\node[anchor=south] at (17.20,3.40) {
    $a_{b,g,1}^{\mathrm{agg}}$
};

\node[anchor=south] at (19.45,3.40) {
    $a_{b,g,2}^{\mathrm{agg}}$
};

\end{scope}

\end{tikzpicture}

\endgroup%
        }
    \caption{Illustration for source-tracked nodal mixing and BESS inventory update under water tank, FIFO, and clean first discharging rules. The intersecting line, parallel line, and unfilled patterns represent progressively lower generator carbon intensities. Green arrows denote BESS charging and discharging. The source $g_k$-s are the assumed order of entry into the BESS inventory, with $g_1$ entering the first. The gray arrows entering the nodal mixture from the left represent local generation and power inflows from upstream buses. The upward and downward gray arrows leaving the mixture represent power supplied to the local demand and transferred to downstream buses, respectively. The smaller initial BESS block represents the charging share, excluding power supplied to local loads and downstream buses. Subsequent block sizes indicate the remaining stored energy and the energy withdrawn during discharge. The dashed region shows the BESS inventory, while the blocks to its right represent the energy withdrawn under each discharge rule. In this example, the inventory is fully depleted after $2$ time steps.}\label{fig:source_tracked_and_fixed_rules}
\end{figure*}

For each node $i$ and generator $g$ it must hold that 
\begin{equation}
\begin{aligned}\label{eq:pi_flow_balance}
    \mathbf{1}_{g\in\mathcal{G}_{i}}p_{g,t}^{\text{G}\star} &+ \sum_{b\in\mathcal{B}_i}\frac{\eta_{b}^{\text{B,d}}a_{b,g,t}^{\text{agg}}}{\Delta t} + \sum_{j\in\mathcal{N}_{i,t}^{\text{in}}}\pi_{g,j,t}\tilde{f}_{\ell=(j,i),t}^{\star} \\
    &= \pi_{g,i,t}\left(d_{i,t}+\sum_{b\in\mathcal{B}_i}p_{b,t}^{\text{B,c}\star}+\sum_{j\in\mathcal{N}_{i,t}^{\text{out}}}\tilde{f}_{\ell=(i,j),t}^{\star}\right),
\end{aligned}
\end{equation}
where indicator $\mathbf{1}_{g\in\mathcal{G}_{i}}=1$ if generator $g$ is connected to node $i$ (zero otherwise). 
This ensures that power from generator $g$ enters the balance only at its connection node. 
The corresponding BESS discharge power attributed to generator $g$ is $\eta_{b}^{\text{B,d}}a_{b,g,t}^{\text{agg}}/\Delta t$. 
The left-hand side of Eq.~\eqref{eq:pi_flow_balance} represents the power inflow attributed to generator $g$, combining its local generation with its contributions delivered through BESS discharge and incoming line flows. Each incoming line carries the generator source composition $\pi_{g,j,t}$ of its sending node. The right-hand side corresponds to the power outflow attributed to the same generator, and applies the source-tracked proportion $\pi_{g,i,t}$ to power consumed by demand, charged to BESS, or transmitted to neighboring nodes. Fig.~\ref{fig:source_tracked_and_fixed_rules} illustrates how the source contributions in this balance are allocated including how the stored energy is subsequently attributed to sources during discharge according to different rules, which we discuss in detail in Section~\ref{sssec:fixed_policy} below. 
After $a_{b,g,t}^{\text{agg}}$ is determined, we can compute $\pi_{g,i,t}$ by solving Eq.~\eqref{eq:pi_flow_balance} for $\pi_{g,i,t}$.

For a fixed operational solution and a feasible source-tracked BESS withdrawal allocation, the following proposition states the existence and uniqueness of $\pi_{g,i,t}$, $\forall g\in\mathcal{G}, i\in\mathcal{N}, t\in\mathcal{T}$.
\begin{proposition}\label{proposition}
    For each operating interval $t\in\mathcal{T}$, suppose that every node $i\in\mathcal{N}$ either has positive local generation or BESS discharge, or has a finite upstream path of positive directed line flows from a node with positive local generation or BESS discharge. The generator source tracked nodal balance eq.~\eqref{eq:pi_flow_balance} has a unique solution $\pi_{g,i,t}$ satisfying $0\leq\pi_{g,i,t}\leq1$, $\forall g\in\mathcal{G}, i\in\mathcal{N}, t\in\mathcal{T}$.
\end{proposition}
\begin{proof}
    See Appendix~\ref{app:pi}.
\end{proof}

With the per-generator power flow contributions $\pi_{g,i,t}$ available, we can then define the NCI
as the average of the generator carbon emission factors weighted by their shares in the nodal power mixture as
\begin{equation}\label{eq:nci}
    w_{i,t} = \sum_{g\in\mathcal{G}}w_{g}^{\text{G}}\pi_{g,i,t}.
\end{equation}
Since the physical generator production and BESS charging and discharging levels are a fixed result of the DCOPF, the only degree of freedom in the NCI calculation is the exact source composition assigned to each BESS discharge, i.e. $a_{b,g,t}^{\text{agg}}$.  
This aggregated discharge composition, however, is constrained by the per-generator contributions to BESS charging in earlier operating intervals.
To keep track of this inventory, we record the source-tracked contributions to the currently stored energy $e_{b,t}^{\star}$ and denote it as the source-tracked BESS inventory $\Lambda_{b,g,t}^{\text{agg}}$ at the end of interval~$t$.
We initialize the BESS inventory as:
\begin{equation}\label{eq:agg_init}
\Lambda_{b,g,0}^{\text{agg}}=\Lambda_{b,g}^{\text{init}}.
\end{equation}

Now, by definition, the aggregated source-tracked BESS withdrawals $a_{b,g,t}^{\text{agg}}$ must satisfy:
\begin{align}
0&\leq a_{b,g,t}^{\text{agg}}
\leq \Lambda_{b,g,t-1}^{\text{agg}}
\label{eq:agg_withdraw_bound}\\
\sum_{g\in\mathcal G}a_{b,g,t}^{\text{agg}}
&=\frac{p_{b,t}^{\text{B,d}\star}\Delta t}{\eta_{b}^{\text{B,d}}}.
\label{eq:agg_withdrawal_total}
\end{align}
Eq.~\eqref{eq:agg_withdraw_bound} prevents withdrawing more of a generator-tagged portion of the inventory than available at the beginning of the interval. Eq.~\eqref{eq:agg_withdrawal_total} ensures that the total source-tracked withdrawal matches the physical discharge. 

The aggregate source-tracked inventory updates~as:
\begin{align}
\Lambda_{b,g,t}^{\text{agg}}
&=\Lambda_{b,g,t-1}^{\text{agg}}-a_{b,g,t}^{\text{agg}}
+\eta_b^{\text{B,c}}\pi_{g,i(b),t}p_{b,t}^{\text{B,c}\star}\Delta t,
\label{eq:agg_inv_update}\\
\sum_{g\in\mathcal G}\Lambda_{b,g,t}^{\text{agg}}
&=e_{b,t}^{\star},
\label{eq:inv_soc_consistency}
\end{align}
Here, node $i(b)$ denotes the index of the node at which BESS $b$ is located. Eq.~\eqref{eq:agg_inv_update} removes the selected source-tracked withdrawal and adds the source composition of the fixed charging energy. Eq.~\eqref{eq:inv_soc_consistency} 
requires the sum of the source-tracked inventory over all generators to reproduce the total energy stored in each BESS. We note that the emissions associated with the delivered energy enter the nodal carbon balance and are traced to consumers while the emissions associated with conversion losses are excluded from the BESS discharge's contribution to consumers' NCI.

We will now use the source-tracked carbon accounting formalism to define a set of rules to set $a_{b,g,t}^{\text{agg}}$, which captures how the source-tracked generator contributions are stored and moved across time intervals
by the BESSs. 
We distinguish between \textit{local rules} (Section~\ref{sssec:fixed_policy}) that follow a  heuristic that is fully defined by local BESS information, i.e.,  its current source-tracked inventory, and optimized \textit{system-informed rules} (Section~\ref{ssec:optimized_accounting_policies}) that consider system-wide metrics and optimize them subject to all BESS inventories.

\subsection{Local BESS Carbon Accounting Rules}
\label{sssec:fixed_policy}

The below rules prescribe how the required BESS discharge is allocated among the available source-tracked inventories. 

\subsubsection{Water tank (Benchmark)}
The water tank local rule is the common approach of accounting for carbon ``stored'' in BESS. See, e.g., \cite{chen2024carbon}.  
This approach treats each BESS as a perfectly blended inventory. 
In the context of our model, that means it withdraws every source-tracked inventory in proportion to its share of the beginning-of-interval aggregate inventory:
\begin{equation}\label{eq:water_tank_proportion_share}
    a_{b,g,t}^{\text{agg}} = 
        \begin{cases}
            \frac{p_{b,t}^{\text{B,d}\star}\Delta t}{\eta_{b}^{\text{B,d}}}\frac{\Lambda_{b,g,t-1}^{\text{add}}}{\sum_{h\in\mathcal{G}\Lambda_{b,h,t-1}^{\text{agg}}}}, 
            & \text{if } \sum_{h\in\mathcal{G}}\Lambda_{b,h,t-1}^{\text{agg}}>0,
            \\
            0,
            & \text{otherwise}.
        \end{cases}
\end{equation}
As a result, this rule applies the same  conventions used in generator source-tracking to BESS discharge.

\subsubsection{FIFO}
The first-in, first-out (FIFO) local rule withdraws source-tracked BESS inventory chronologically. 
To preserve the temporal order of the energy attributed to each generator, we equip inventory with an additional charging interval index $\tau$ that identifies when the source-tracked energy entered the BESS inventory. 
Accordingly, $\Lambda_{b,\tau,g,t}$ denotes the energy remaining in BESS $b$ at the end of operating interval $t$, source-tracked to generator $g$ and associated with charging interval~$\tau$. Further, we introduce an auxiliary variable $a_{b,\tau,g,t}$ that denotes the energy withdrawn from the available inventory $\Lambda_{b,\tau,g,t-1}$.
The charging time $\tau=0$ represents inventory present before the modeled horizon, which we initialize as $\Lambda_{b,0,g,0}=\Lambda_{b,g}^{\text{init}}$.
With this information, FIFO selects the source-tracked withdrawal $a_{b,g,t}^{\rm agg}$ based on the charging order, oldest first.

Algorithm~\ref{alg:fifo} details the procedure for each BESS at a single time step.
During operating interval $t$, the rule assigns the required BESS withdrawal to the available inventory in increasing order of the charging-interval index $\tau$. 
Thus, inventory associated with an earlier charging interval is fully withdrawn before inventory associated with a later charging interval is used (Algorithm~\ref{alg:fifo}, Line~\ref{algline:fifo_comp_wdr_cond}-\ref{algline:fifo_comp_wdr_new_require}). 
Line~\ref{algline:fifo_comp_wdr} of Algorithm~\ref{alg:fifo} allocates the entire remaining source-tracked inventory associated with the earliest eligible inventory origin $\tau'$ to the current withdrawal and sets the corresponding end-of-interval inventory to zero. Line~\ref{algline:fifo_comp_wdr_new_require} then reduces the remaining discharge power requirement $\tilde{p}$ by this withdrawal.
If the withdrawal required to deliver $p_{b,t}^{\text{B,d}\star}\Delta t$ to the network only partially depletes the inventory associated with a given $\tau$, the withdrawal from that charging interval is split across its generator-specific source-tracked components in proportion to their available inventories $\Lambda_{b,\tau,g,t-1}$ associated with the largest needed $\tau$. 
Formally:
\begin{equation}\label{eq:fifo_tau_prop}
    a_{b,\tau,g,t}=\frac{\Lambda_{b,\tau,g,t-1}}{\sum_{g'\in\mathcal{G}}\Lambda_{b,\tau,g',t-1}}\frac{\tilde{p}\Delta t}{\eta_b^{\text{B,d}}},
\end{equation}
where $\tilde{p}\Delta t$ denotes the energy that remains to be delivered to the network (Algorithm~\ref{alg:fifo}, Line~\ref{algline:fifo_prop_wdr}).

Summing the FIFO withdrawals over inventory origins recovers the aggregate source-tracked withdrawals as
\begin{equation}
a_{b,g,t}^{\text{agg}}
=\sum_{\tau=0}^{t-1}a_{b,\tau,g,t}, 
\label{eq:fifo_a_agg_wdr_equal}
\end{equation}
with $a_{b,g,t}^{\text{agg}}$ satisfies Eq.~\eqref{eq:agg_withdrawal_total} (Algorithm~\ref{alg:fifo}, Line~\ref{algline:fifo_a_agg}). The inventory updates as
\begin{align}
\Lambda_{b,\tau,g,t}
&=\Lambda_{b,\tau,g,t-1}-a_{b,\tau,g,t}, \quad \tau\in\{0,\cdots, t-1\}
\label{eq:fifo_lambda_origin_update}\\
\Lambda_{b,t,g,t}
&=\eta_b^{\text{B,c}}\pi_{g,i(b),t}
 p_{b,t}^{\text{B,c}\star}\Delta t,
\label{eq:fifo_lambda_new}
\end{align}
and the aggregate source-tracked inventory updates as
\begin{equation}\label{eq:agg_inv_update_fifo}
    \Lambda_{b,g,t}^{\text{agg}} = \sum_{\tau=0}^{t}\Lambda_{b,\tau,g,t}.
\end{equation}
Eq.~\eqref{eq:fifo_lambda_origin_update} carries each existing inventory origin class forward after withdrawal (Algorithm~\ref{alg:fifo}, Line~\ref{algline:fifo_new_inv}). After determining the aggregate withdrawals for all BESS units at operating interval $t$, we solve Eq.~\eqref{eq:pi_flow_balance} for $\pi_{g,i,t}$ and use the resulting source shares to calculate the new charging inventory origin $\Lambda_{b,t,g,t}$ using Eq.~\eqref{eq:fifo_lambda_new} (Algorithm~\ref{alg:fixed_policies}, Line~\ref{algline:fixed_rules_fifo_inv_update}). Subsequently, Eq.~\eqref{eq:agg_inv_update_fifo} calculates the aggregate source-tracked inventory for FIFO, relating to Eq.~\eqref{eq:agg_inv_update} for other rules (Algorithm~\ref{alg:fixed_policies}, Line~\ref{algline:fixed_rules_fifo_inv_update}).

\begin{algorithm}[t]
\small
\caption{FIFO at time $t$ for BESS $b$}
\label{alg:fifo}
\begin{algorithmic}[1]
\State Set $\tilde{p} \gets p_{b,t}^{\text{B,d}\star}$ and $\mathcal{H} = \{0, \cdots, t-1\}$.
\While{$\mathcal{H}\neq\varnothing$}
    \State Select $\tau' \gets \min_{\tau\in\mathcal{H}}\tau$
    \State $\mathcal{H} \gets\mathcal{H} \setminus \{\tau'\}$
    \If{$\tilde{p} \geq (\eta_b^{\text{B,d}}/\Delta t)\sum_{g\in\mathcal{G}}\Lambda_{b,\tau',g,{t-1}}$} \label{algline:fifo_comp_wdr_cond}
        \State $\forall g\in\mathcal{G}$: $a_{b,\tau',g,t} \gets \Lambda_{b,\tau',g,t-1}$, $\Lambda_{b,\tau',g,t} \gets 0$ \label{algline:fifo_comp_wdr}
        \State $\tilde{p} \gets \tilde{p} - (\eta_b^{\text{B,d}}/\Delta t)\sum_{g\in\mathcal{G}}a_{b,\tau',g,t}$ \label{algline:fifo_comp_wdr_new_require}
    \Else
        \State $\forall g\in\mathcal{G}$: update $a_{b,\tau',g,t}$ using Eq.~\eqref{eq:fifo_tau_prop} with $\tau=\tau'$. \label{algline:fifo_prop_wdr}
        \State $\forall g\in\mathcal{G}$: update $\Lambda_{b,\tau',g,t}$ using Eq.~\eqref{eq:fifo_lambda_origin_update} with $\tau=\tau'$. \label{algline:fifo_new_inv}
        \State $\tilde{p} \gets 0$.
    \EndIf
\EndWhile
\State Calculate $a_{b,g,t}^{\text{agg}}$ using Eq.~\eqref{eq:fifo_a_agg_wdr_equal}. \label{algline:fifo_a_agg}
\end{algorithmic}
\end{algorithm}

\subsubsection{Clean first}
The clean-first local rule ranks the available source-tracked inventories by the carbon emission factor $w_{g}^{\text{G}}$ of their associated generators. Algorithm~\ref{alg:clean_first} details the procedure for each BESS at a single time step. This rule allocates the required withdrawal first to the inventory with the lowest emission factor, exhausting that inventory before proceeding to the next-lowest emission factor (Algorithm~\ref{alg:clean_first}, Line~\ref{algline:cf_comp_wdr_cond}-\ref{algline:cf_comp_wdr_new_require}). Line~\ref{algline:cf_prop_wdr_a_agg} of Algorithm~\ref{alg:clean_first} allocates the entire available source-tracked inventory attributed to each generator $g\in\mathcal{G}_{w'}$ to the current withdrawal, exhausting the inventory associated with the selected carbon emission factor $w'$. Line~\ref{algline:cf_comp_wdr_new_require} then reduces the remaining discharge power requirement $\tilde{p}$ by the network supplied by these withdrawals. If only part of the combined inventory associated with a given emission factor is withdrawn, the withdrawal $a_{b,g,t}^{\text{agg}}$ is allocated among the corresponding source-tracked inventories in proportion to their available amounts (Algorithm~\ref{alg:clean_first}, Line~\ref{algline:cf_prop_wdr_a_agg}). Formally:
\begin{equation}\label{eq:cf_prop_wdr_a_agg}
    a_{b,g,t}^{\text{agg}} = \frac{\tilde{p}\Delta t}{\eta_{b}^{\text{B,d}}}\frac{\Lambda_{b,g,t-1}^{\text{add}}}{\sum_{g'\in\mathcal{G}_{w'}}\Lambda_{b,g',t-1}^{\text{agg}}}, \quad \forall g\in\mathcal{G}_{w'}
\end{equation}
where $\tilde{p}\Delta t/\eta_{b}^{\text{B,d}}$ represents the required energy withdrawal and the inventory ratio determines each generator's share. We note that Eq.~\eqref{eq:cf_prop_wdr_a_agg} applies the water tank benchmark rule in Eq.~\eqref{eq:water_tank_proportion_share} to the remaining withdrawal within $\mathcal{G}_{w'}$, i.e., the set of generators that currently have the lowest carbon emission factor $w'$
among generators with source-tracked inventory still available for withdrawal at the corresponding time step. 
In addition, \eqref{eq:cf_prop_wdr_a_agg} replaces $p_{b,t}^{\text{B,d}\star}$ with the remaining discharge power requirement $\tilde{p}$.

\begin{algorithm}[t]
\small
\caption{Clean first at time $t$ for BESS $b$}
\label{alg:clean_first}
\begin{algorithmic}[1]
    \State Set
    $\tilde{p} = p_{b,t}^{\text{B,d}\star}$, $\mathcal{W}
    = \{w_g^{\text G}:g\in\mathcal G\}$.

    \While{$\mathcal{W}\neq\varnothing$}
        \State Select
        $w'\gets\arg\min_{w\in\mathcal{W}} w$.
        \State Set
        $\mathcal{G}_{w'}
        \gets \{g\in\mathcal G:w_g^{\text G}\in w'\}$.
        \State
        $\mathcal W \gets \mathcal{W}\setminus w'$.

        \If{$\tilde{p}\geq(\eta_b^{\text{B,d}}/\Delta t)\sum_{g\in\mathcal G_{w'}}
            \Lambda_{b,g,t-1} \label{algline:cf_comp_wdr_cond}^{\text{agg}}$}
            \State $\forall g\in\mathcal G_{w'}$:
            $a_{b,g,t}^{\text{agg}}
            \gets \Lambda_{b,g,t-1}^{\text{agg}}$. \label{algline:cf_comp_wdr_a_agg}

            \State $\tilde{p}
            \gets 
            \tilde{p}
            -
            (\eta_b^{\text{B,d}}/\Delta t)
            \sum_{g\in\mathcal G_{w'}}
            a_{b,g,t}^{\text{agg}}$. \label{algline:cf_comp_wdr_new_require}

        \Else
            \State $\forall$ $g\in\mathcal G_{w'}$: calculate $a_{b,g,t}^{\text{agg}}$ using eq.~\eqref{eq:cf_prop_wdr_a_agg} \label{algline:cf_prop_wdr_a_agg}

            \State
            $\tilde{p}\gets 0$.
        \EndIf
    \EndWhile
\end{algorithmic}
\end{algorithm}

\subsubsection{Evaluation across operation intervals}
Algorithm~\ref{alg:fixed_policies} summarizes the sequential execution of the local rules over the operating horizon. At each operating interval $t$, the selected rule first determines the source-tracked withdrawals for all BESS units. The source-tracked balance in Eq.~\eqref{eq:pi_flow_balance} then determines the nodal generator source shares $\pi_{g,i,t}$, from which we calculate the NCI $w_{i,t}$ using Eq.~\eqref{eq:nci} (Algorithm~\ref{alg:fixed_policies}, line~\ref{algline:fixed_rules_all_pi_nci}). We subsequently update the source-tracked BESS inventories $\Lambda_{b,g,t}^{\text{agg}}$ according to Eq.~\eqref{eq:agg_init}-\eqref{eq:inv_soc_consistency} (Algorithm~\ref{alg:fixed_policies}, line~\ref{algline:fixed_rules_fifo_inv_update} and \ref{algline:fixed_rules_lambda_agg_wt_cf}). This update subtracts the source-tracked withdrawals from the preceding inventories and adds the source-tracked charging inflows. The procedure then advances to the next operating interval. 

\begin{algorithm}[t]
\small
\caption{Sequential evaluation of local rules}
\label{alg:fixed_policies}
\begin{algorithmic}[1]
\Require \begin{tabular}[t]{@{}l@{}}
     Initial source inventories: $\Lambda_{b,g}^{\text{init}}$, $\forall b\in\mathcal{B}, g\in\mathcal{G}$; \\
     Fixed DCOPF values in~\eqref{eq:optimal_stage1_var_set}. 
\end{tabular}
\State Initialize $\Lambda_{b,g,0}^{\text{agg}}\gets\Lambda_{b,g}^{\text{init}}$, $\Lambda_{b,0,g,0}\gets\Lambda_{b,g}^{\text{init}}$, $\forall b\in\mathcal{B},g\in\mathcal{G}$
\For{$t=1,\ldots,T$}
    \For{each BESS $b\in\mathcal B$}
        \If{water tank}
            \State Allocate $a_{b,g,t}^{\text{agg}}$ proportionally by~\eqref{eq:water_tank_proportion_share}
        \ElsIf{FIFO}
            \State Call Algorithm~\ref{alg:fifo}.
        \Else
            \State Call Algorithm~\ref{alg:clean_first}.
        \EndIf
    \EndFor
    \State Solve~\eqref{eq:pi_flow_balance} for $\pi_{g,i,t}$ and compute NCI $w_{i,t}$ from~\eqref{eq:nci}. \label{algline:fixed_rules_all_pi_nci}
    \If{FIFO}
        \State Update $\Lambda_{b,t,g,t}$ by Eq.~\eqref{eq:fifo_lambda_new} and then $\Lambda_{b,g,t}^{\text{agg}}$ by Eq.~\eqref{eq:agg_inv_update_fifo}.\label{algline:fixed_rules_fifo_inv_update}
    \Else
        \State Update aggregate inventories $\Lambda_{b,g,t}^{\text{agg}}$ by Eq.~\eqref{eq:agg_inv_update}.\label{algline:fixed_rules_lambda_agg_wt_cf}
    \EndIf
\EndFor
\State Compute ${\text{Disp}^{\text{nci}}}$, $K$, and ${\text{Dev}^{\text{nci}}}$ from~\eqref{eq:car_disp_defi}~\eqref{eq:nci}~\eqref{eq:ter_inv_dev}, respectively.
\end{algorithmic}
\end{algorithm}

\subsection{Optimized BESS Carbon Accounting System-informed Rules}
\label{ssec:optimized_accounting_policies}

The local rules discussed above define the withdrawal allocations without considering the resulting system-wide spatial and temporal distribution of NCI. 
In contrast, we now introduce NCI performance metrics and allocation rules that incorporate these metrics into their withdrawal allocation decisions. The first performance metric, \textit{carbon dispersion} ($\text{Disp}_{t}^{\text{nci}}$) quantifies the spatial variation in NCI across demand nodes at each interval relative to the system wide demand-weighted mean NCI $\mu_{t}$: 
\begin{equation*}
    \mu_{t} = \frac{\sum_{i\in\mathcal{N}}d_{i,t}w_{i,t}}{\sum_{i\in\mathcal{N}}d_{i,t}}.
\end{equation*}
We note that using $\mu_{t}$ as the carbon intensity for all electricity consumed in interval $t$ would assign the same total emissions to consumers as using the NCI at each load bus. With $\delta_{i,t}^{\text{car}} = \left|w_{i,t}-\mu_{t}\right|$ denoting the absolute deviation of NCI at node $i$ from this mean, we compute the system carbon dispersion~as 
\begin{equation}\label{eq:car_disp_defi}
    \text{Disp}^{\text{nci}} = \sum_{t\in\mathcal{T}}\text{Disp}_{t}^{\text{nci}} = \sum_{t\in\mathcal{T}}\Delta t\sum_{i\in\mathcal{N}}d_{i,t}\delta_{i,t}^{\text{car}}.
\end{equation}

For each BESS, the terminal physical energy SOC is fixed during operations as per Eq~\eqref{eq:bess_tar} and \eqref{eq:inv_soc_consistency}.
However, the the source-tracked composition of this terminal energy remains flexible. 
Because we evaluate the NCI dispersion only over modeled operating intervals in $\mathcal{T}$, carbon ``remaining'' in the BESS units are not accounted for within this metric.
Without further control of the terminal source composition, the optimizer could therefore improve in-horizon NCI dispersion by preferentially withdrawing favorable source components while retaining less favorable components beyond the modeled horizon.
To limit this effect, we penalize the deviation of the terminal source-inventory from a prescribed target. 
We formalize this aggregate carbon-weighted absolute deviation as
\begin{equation}\label{eq:ter_inv_dev}
    \delta_{b,g}^{\text{inv}} = w_{g}^{\text{G}}\left[\Lambda_{b,g,T}^{\text{agg}} - e_{b,g,T}^{\text{tar}}\right]_{+} \quad \text{and} \quad \text{Dev}_{i}^{\text{nci}} = \sum_{b\in\mathcal{G}}\sum_{g\in\mathcal{G}}\delta_{b,g}^{\text{inv}}.
\end{equation}
This deviation model is a general formulation that does not necessarily need to be enforced at at per-generator resolution. 
For example, this could reflect a monetary penalty on retained carbon for which the BESS might be accountable. 

\subsubsection{Min-dispersion}\label{subsubsec:dispersion}
The min-dispersion is motivated by spatial parity in how carbon is attributed to electricity consumption. The goal is for consumers at different locations in the network who use the same amount of electricity within the same operating interval to receive similar carbon information. Consumption based carbon allocation has already been considered in transmission planning equity measures, and recent dispatch research directly addresses locational differences in NCI \cite{sun2017analysis,sun2026twostage}. Consumer preferences for lower carbon electricity further establish the economic relevance of carbon allocation \cite{jiang2026consumer}.
The recent research provides mean absolute deviation as an established way to measure differences around a common mean, including demand-weighted formulations \cite{ogryczak2000inequality,ogryczak2009equitable,tsang2026convex}.
We apply this idea to the absolute difference between each load bus NCI and the demand-weighted mean NCI across the system, i.e. weighting each difference by the corresponding electricity consumption. The weighting gives each consumed energy the same importance \cite{ogryczak2009equitable}. The min-dispersion coordinates BESS withdrawals over the operating horizon to reduce these within-interval spatial differences.  
The rule is defined as:
\begin{align}
\min_{a_{b,g,t}} \quad 
    & \lambda_{\delta}^{\text{car}}\text{Disp}^{\text{nci}}
+\lambda_{\delta}^{\text{inv}}\text{Dev}^{\text{nci}} \label{eq:dis_obj} \\
\text{s.t.}\quad 
    & \text{Eqs.
    ~\eqref{eq:pi_flow_balance} to \eqref{eq:inv_soc_consistency}}.
    \notag
\end{align}
The first term in~\eqref{eq:dis_obj} rewards spatial parity in demand-side carbon intensity over the horizon and the second term penalizes the deviation of all BESSs from the target carbon intensity of their remaining energy inventory.
Parameters $\lambda_{\delta}^{\text{car}}$ and $\lambda_{\delta}^{\text{inv}}$ can be tuned to prioritize the two parts of the objective.

\subsubsection{Capping}\label{subsubsec:cap}
Capping, the system-informed rule addresses the absolute level of the highest NCI.
A small dispersion can occur when all intensities are similarly high, so reducing differences alone does not control the largest value \cite{ogryczak2009equitable,chen2023guide}. A maximum criterion also gives explicit attention to an included node with a high intensity even when its demand is too small to contribute substantially to demand-weighted dispersion. NCI limits have precedents in power scheduling and day-ahead market clearing \cite{wang2022optimal,ligao2023market}, and min-max allocation has also been studied in power-flow tracing for transmission charges \cite{rao2010minmax}. Following the standard upper-bound representation of a maximum, we introduce a common variable $K$ bounding the NCI at every regulated node and operating interval. The capping selects BESS withdrawals by balancing this maximum against terminal source-inventory deviation. Mathematically,
\begin{subequations}
\begin{align}
\min_{a_{b,g,t}, K\ge0} \quad
    & \lambda_{K}^{\text{car}}K +\lambda_{ \delta}^{\text{inv}}\text{Dev}^{\text{nci}} \label{eq:cap_obj} \\
\text{s.t.}\quad 
    & \text{Eqs.}
    ~\eqref{eq:pi_flow_balance} \text{ to } \eqref{eq:inv_soc_consistency},
    \notag \\
    & w_{i,t} \leq K,\qquad \forall i,t. \label{eq:cap_const}
\end{align}
\end{subequations}
The objective \eqref{eq:cap_obj} jointly balances the worst-case NCI $K$ \eqref{eq:cap_const} against terminal source inventory deviation $\text{Dev}^{\text{nci}}$. 

\subsubsection{Cap-constrained min-dispersion}\label{subsubsec:CCDR}
The cap-constrained dispersion system-informed rule (CCDR) addresses a prescribed intensity requirement together with a preference for a less dispersed allocation. Existing carbon-aware scheduling studies establish the use of explicit nodal intensity limits \cite{wang2022optimal,ligao2023market}, but a ceiling alone does not specify the preferred distribution of intensities below it. Inspired by the idea of optimizing one criterion while limiting another, CCDR minimizes the same objective as the min-dispersion subject to a prescribed cap on the maximum NCI for all nodes and operating intervals \cite{mavrotas2009epsilon, haimes1971bicriterion}. The cap is imposed as a constraint, making the ceiling an explicit requirement on every feasible allocation. By varying the cap, the CCDR describes how the best attainable weighted objective combining dispersion and terminal source-inventory deviation changes as the uniform upper bound on NCI is tightened. Specifically, CCDR minimizes the same objective \eqref{eq:CCDR_obj} as the min-dispersion while requiring $w_{i,t}\leq\bar K_{\text{CCDR}}$, $\forall$ $i\in\mathcal N$, $t\in\mathcal T$. 
\begin{subequations}
    \begin{align}
        \min_{a_{b,g,t}} \quad 
    & \lambda_{\delta}^{\text{car}}\text{Disp}^{\text{nci}}
+\lambda_{\delta}^{\text{inv}}\text{Dev}^{\text{nci}} \label{eq:CCDR_obj} \\
\text{s.t.}\quad 
    & \text{Eqs.}
    ~\eqref{eq:pi_flow_balance} \text{ to } \eqref{eq:inv_soc_consistency},
    \notag \\
    & w_{i,t} \leq \bar{K}_{\text{CCDR}},\qquad \forall i, t. \label{eq:CCDR_cap_const}
    \end{align}
\end{subequations}
The cap \eqref{eq:CCDR_cap_const} is imposed as a constraint rather than combined directly with $\text{Disp}^{\text{nci}}$, because $\text{Disp}^{\text{nci}}$ and $K$ have different units and rule interpretations. By varying $\bar K_{\text{CCDR}}$, the CCDR family describes how the best attainable dispersion changes as the universal NCI requirement is tightened.

\section{Case Study}\label{sec:case_study}
The case study evaluates the BESS discharge accounting rules in Sec.~\ref{sec:policy} and examines how do they affect NCI across nodes and operating intervals. 
We consider a $24$-hour operating horizon with $1$-hour operating intervals and evaluate the proposed rules using a modified $6$-bus test system based on \cite{chen2025nodal} and a modified $118$-bus test system based on \cite{zimmerman2010matpower}. 
We retain the network topology of each test system and add BESSs subject to prescribed initial and terminal SOC constraints.

\subsection{Dispatch results}

\begin{figure}
    \centering
    \includegraphics[trim={0, 1.1cm, 0, 0}, clip, width=1.0\linewidth]{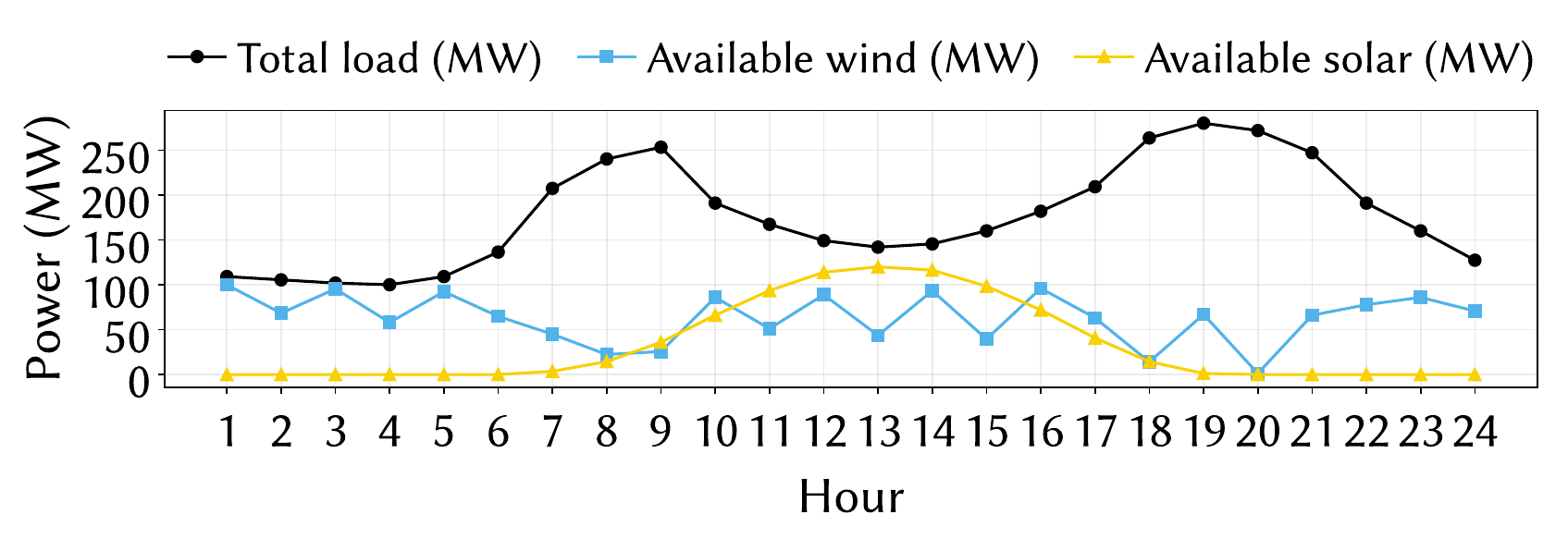}
    \vspace{0.5em}
    \includegraphics[trim={0, 1.1cm, 0, 0}, clip, width=1.0\linewidth]{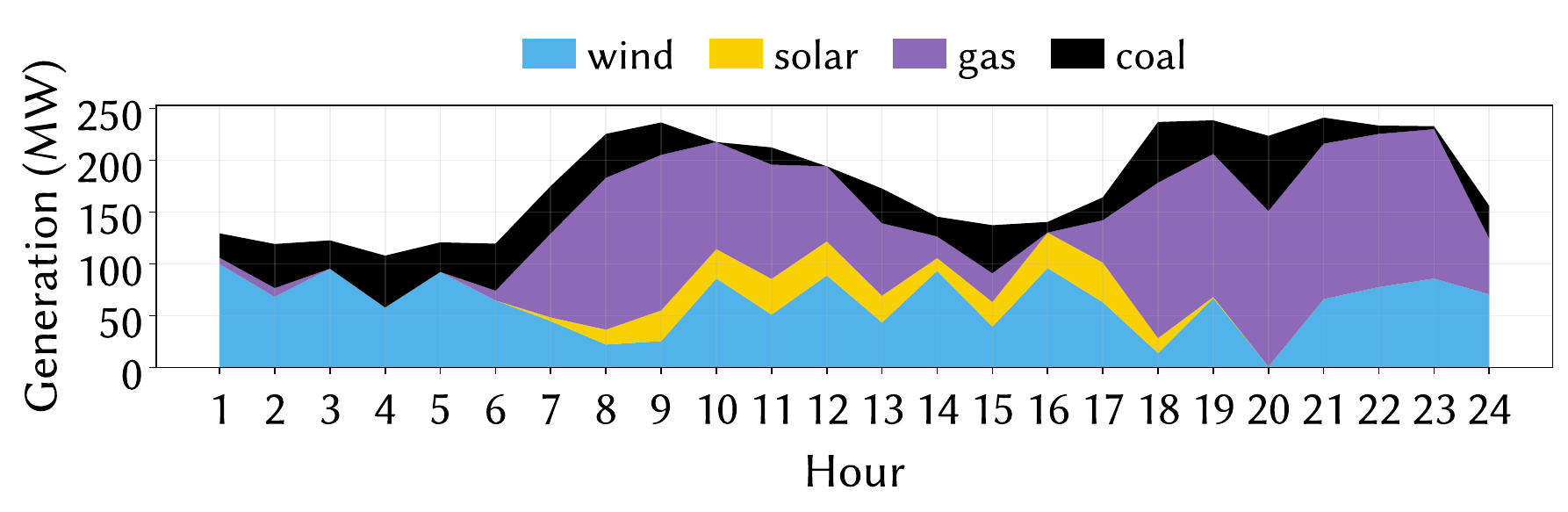}
    \vspace{0.5em}
    \includegraphics[width=1.0\linewidth]{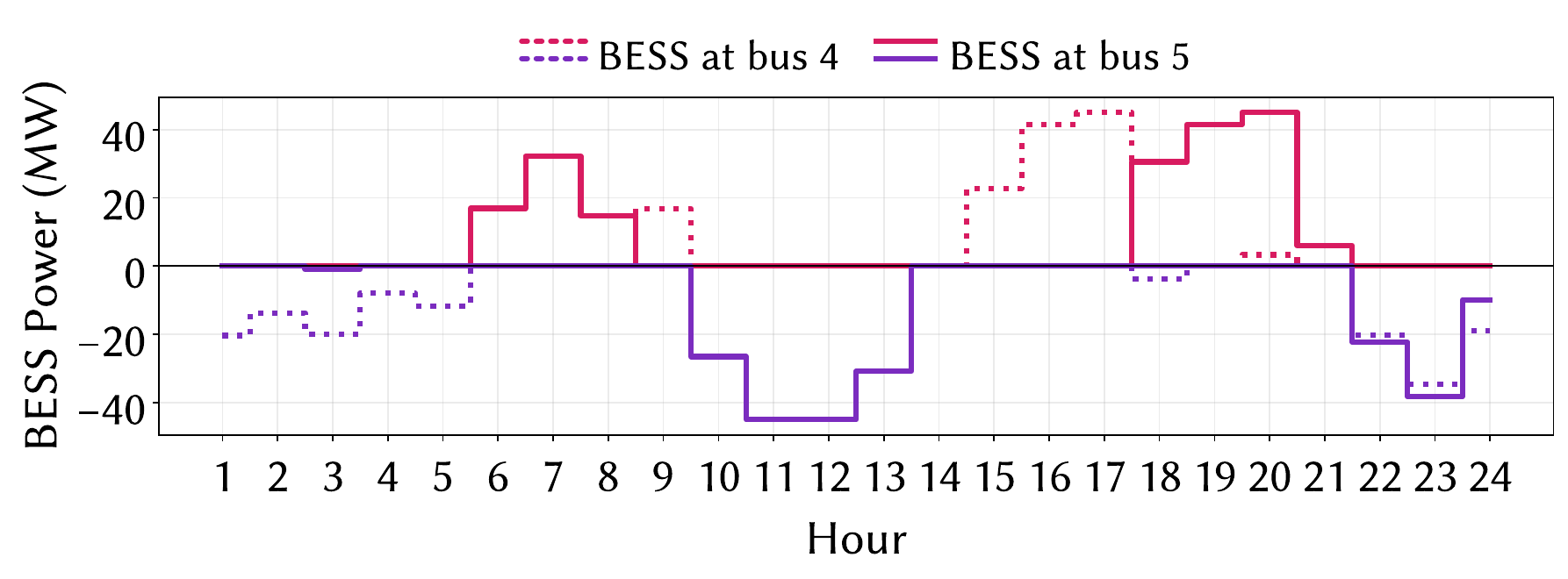}
    \caption{Operations stage of the $6$-bus test system. The top plot shows hourly demand and renewable availability, the middle plot shows generation per fuel type, and the bottom plot shows BESS charging and discharging status. In the bottom plot, purple and pink denote charging and discharging, respectively.}
    \label{fig:s1_operation}
\end{figure}

\begin{figure}
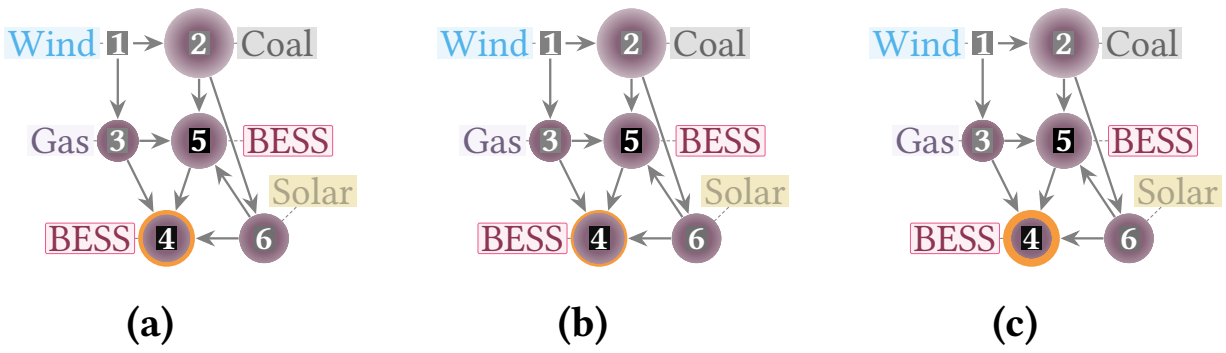

    \centering
    \begin{subfigure}{0.325\linewidth}
        \centering
        \resizebox{\linewidth}{!}{%
            \input{6_wt_disp_soc65_h15_tikzpic}%
        }
        \caption{}
        \label{fig:6_wt_disp_soc65_h15}
    \end{subfigure}
    \hfill
    \begin{subfigure}{0.325\linewidth}
        \centering
        \resizebox{\linewidth}{!}{%
            \input{6_fifo_disp_soc65_h15_tikzpic}%
        }
        \caption{}
        \label{fig:6_fifo_disp_soc65_h15}
    \end{subfigure}
    \hfill
    \begin{subfigure}{0.325\linewidth}
        \centering
        \resizebox{\linewidth}{!}{%
            \input{6_cf_disp_soc65_h15_tikzpic}%
        }
        \caption{}
        \label{fig:6_cf_disp_soc65_h15}
    \end{subfigure}
    \caption{NCI and power flow comparisons for the 6-bus network at hour 15. The radius of the purple halos around each node increases linearly with the nodal NCI under the water tank (a), the FIFO (b), and the clean-first (c).
    The additional orange halos indicate an increase in NCI under the min-dispersion.
    Arrows show the directions of the realized physical flows.
    }
    \label{fig:6_policy_compare}
\end{figure}

We solve the DCOPF by minimizing generation and BESS operating costs. We set wind and solar generation cost $\$2$ and $\$1$ per MWh, respectively. The $6$-bus system uses $\$24$ MWh for coal and $\$55$ MWh for gas, while the $118$-bus system uses $256$-segment piecewise-linear approximations of the MATPOWER \textit{case118} thermal cost curves \cite{zimmerman2010matpower}. BESS charging and discharging incur costs of $\$0.05$ and $\$0.01$ per grid-side MWh. At $50\%$ initial and terminal SOC, generation and BESS costs total $\$118,370.87$ and $\$34.31$ in the $6$-bus system and $\$2,442,868.96$ and $\$63.81$ in the $118$-bus system. We note that initial and terminal SOC default to $50\%$, with $0\%$ and $100\%$ denoting each BESS's lower and upper energy bounds \cite{xu2017factoring}. We note that under this definition carbon may be retained in the inventory even at a 0\% SOC due to a positive lower bounds limit, which is common to avoid deep discharge and protect battery life \cite{li2022linearizing}. To illustrate the DCOPF dispatch results, Fig.~\ref{fig:s1_operation}\;(top) shows the hourly total system demand and maximum available wind and solar generation for the $6$-bus test system. 
After solving the DCOPF, Fig.~\ref{fig:s1_operation}\;(middle) shows the resulting hourly generation dispatch by technology. 
Fig.~\ref{fig:s1_operation}\;(bottom) reports the hourly charging and discharging power profiles of the BESS units, which are connected to buses $4$ and $5$. (See also Fig.~\ref{fig:6_policy_compare}, which shows the 6-bus system topology). 
All BESSs are 4-hour storages.
We see in Fig.~\ref{fig:s1_operation} that both BESSs discharge at high-demand low-renewable hours in the morning and evening, and charge during mid-day, as expected.
The 118-bus test results pass the same sanity check during the operation stage, but we omit reporting detailed results here for the sake of brevity.

\begin{figure*}
    \centering    \includegraphics[width=0.95\linewidth]{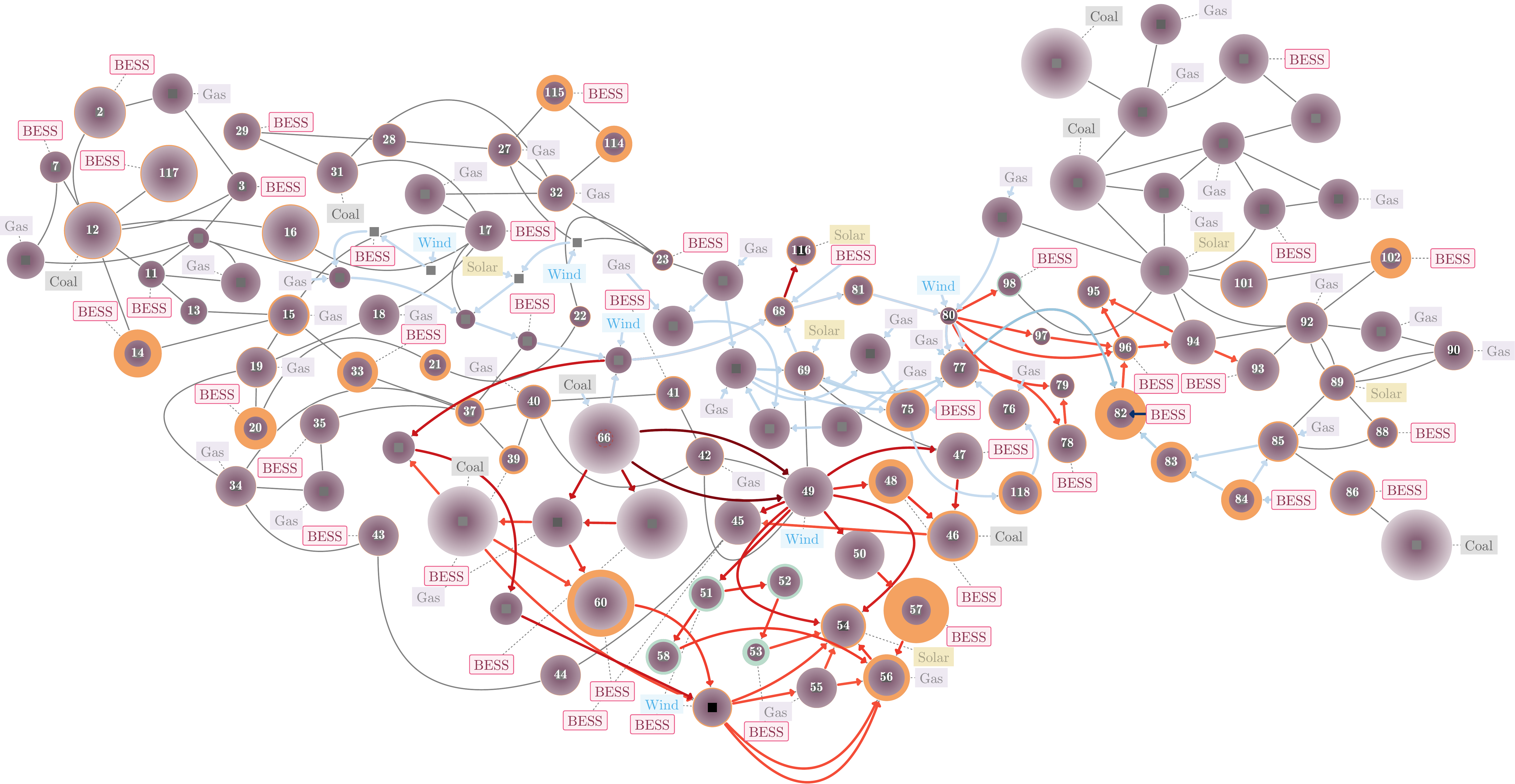}
    \caption{Illustration of NCI and power flow contributions for the 118-bus network at hour 19.
    The darker a node (shown as squares), the more load it hosts.
    The radius of the purple halos around each node increases linearly with the nodal NCI under the water tank benchmark. Orange (mint green) halos indicate an increase (decrease) in NCI under the min-dispersion. 
    Only nodes where the NCI changes receive a number label. 
    For further illustration, the red arrows track power flow contributions \textit{departing} from bus 66 through the network. 
    Blue arrows track the power flow contributions \textit{arriving} at bus 82.}
    \label{fig:118_soc50_hour19_66_82}
\end{figure*}

\subsection{Analysis of rules}

The physical dispatch results remain fixed and we now discuss how the derived BESS carbon management rules can affect NCI without any changes to these dispatch results. 
We first analyze the two networks at a given hour to illustrate carbon source-tracking before analyzing specific effects on NCI metrics and BESS inventories. 
The following Section~\ref{ssec:impact_of_SOC_sontraints} shows further results and discusses the sensitivity of the results to SOC charging requirements.

\subsubsection{Spatial distribution of NCI and carbon flows}
Figs.~\ref{fig:6_policy_compare} and \ref{fig:118_soc50_hour19_66_82} show the networks' topology and illustrate a comparison between local rules and the min-dispersion.
First, both Figs.~\ref{fig:6_policy_compare} and \ref{fig:118_soc50_hour19_66_82} provide some additional insights on realized power and resulting carbon flow. 
In the 6-bus system (Fig.~\ref{fig:6_policy_compare}), we show the realized flow through the system across all lines.
For the shown hour, we see that only nodes 4 and 5 are ``reachable`` by BESS power, which directly impacts the nodes that can be affected by the rules. 
For the more complex 118-bus system (Fig~\ref{fig:118_soc50_hour19_66_82}) we show two specific flow examples. The red arrows show how the flow from  node 66, which hosts a large-scale coal plant, expands through the network, which illustrates how only a subset of NCIs is influenced by the emissions generated at this node. 
The blue arrows, on the other hand, show which nodes contribute to the NCI of node 82, indicating that its NCI can be managed potentially by four BESSs at nodes 82 (local BESS), 84, 75, and 68.
\footnote{If, for example, the load at nodes 82 had a low-emission power supply contract with any of these BESSs, not only could the two parties account for this relationship, but the BESSs could also adjust their accounting rules to the greatest benefit of the load at bus 82.}

Figs.~\ref{fig:6_policy_compare} and \ref{fig:118_soc50_hour19_66_82} further provide a visual comparison of the NCIs between the local rules and the min-dispersion for the 6-bus case, and the water tank and the min-dispersion for the 118-bus case. 
We limit ourselves to these combinations for conciseness of the paper. 
In the 6-bus case (Fig.~\ref{fig:6_policy_compare}), for the given hour, the min-dispersion has limited options and chooses to increase NCI to meet its objective. 
The differences across the rules show that the clean-first leads to the smallest NCI in this instance, whereas the FIFO is already close to the min-dispersion outcome. 
In the 118-bus case, we observe that, relative to the water tank approach, the min-dispersion both increases and reduces NCIs across the system to meet the system-informed goal.

\subsubsection{Maximum NCI}
\begin{figure}
    \centering    
    \includegraphics[width=1.0\linewidth]{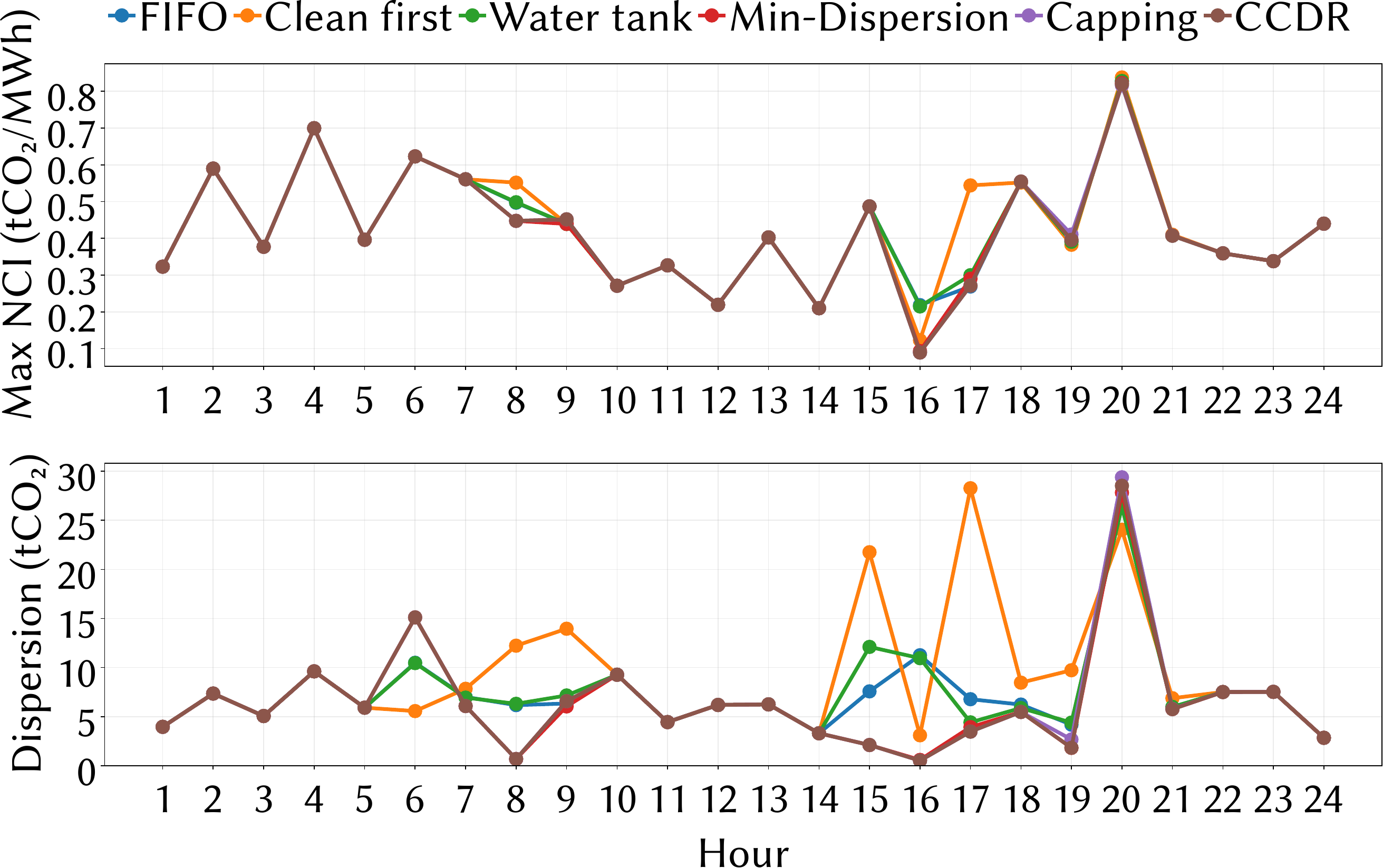}
    \caption{Hourly maximum NCI (top) and hourly demand-weighted NCI dispersion (bottom) under all accounting rules.}
    \label{fig:s2_hourly_nci_dispersion_nci}
\end{figure}

The following analyses focuses on the $6$-bus system for better illustration.
Specifically, to focus on the analysis of maximum NCI and cap constraints at load buses $4$, $5$, and $6$. 
Fig.~\ref{fig:s2_hourly_nci_dispersion_nci} shows the hourly maximum NCI across all nodes under the six accounting rules. 
For all rules, the maximum NCI occurs at hour~$20$ and node 6.)
This is because the BESSs in the system are limited in their ability to influence NCI due to physical dispatch. 
As shown in Fig.~\ref{fig:s1_operation}, the BESS at node 4 is scheduled to not discharge.
The BESS at node 5 is discharging mostly low-carbon inventory at hour 20 (see also Fig.~\ref{fig:s2_inventory_comp_disp_cap_CCDR}), but the physical flows prevent this low-carbon power to reach bus 6.
However, our experiments show that nodes attaining the hourly maximum outside of hour 20 vary and differ across rules at hours~$16$, $17$, and $19$. 
These hours coincide with physical BESS discharge, during which different source compositions assigned to discharged energy actively change the NCIs of the load buses. 

\subsubsection{Carbon dispersion}
Fig.~\ref{fig:s2_hourly_nci_dispersion_nci} now shows the demand-weighted NCI dispersions. 
We again observe that the high carbon intensity and the resulting NCI dispersion during hour 20 cannot be resolved by the BESSs due to the physical discharging and flow schedules. 
However, during the BESS discharging hours between hours 14 to 19, we observe that the system-informed rules are able to significantly reduce NCI dispersion relative to the water tank benchmark. 
FIFO, interestingly, amplifies differences in NCI across the system.
Further, we note that  Fig.~\ref{fig:s2_hourly_nci_dispersion_nci} shows that the clean first attains its maximum hourly dispersion during the second period of BESS discharge. 
The profiles demonstrate that a lower total dispersion does not imply lower dispersion in every operating interval.

\subsubsection{BESS withdrawals and source inventories}

\begin{figure}
    \centering    \includegraphics[width=1.0\linewidth]{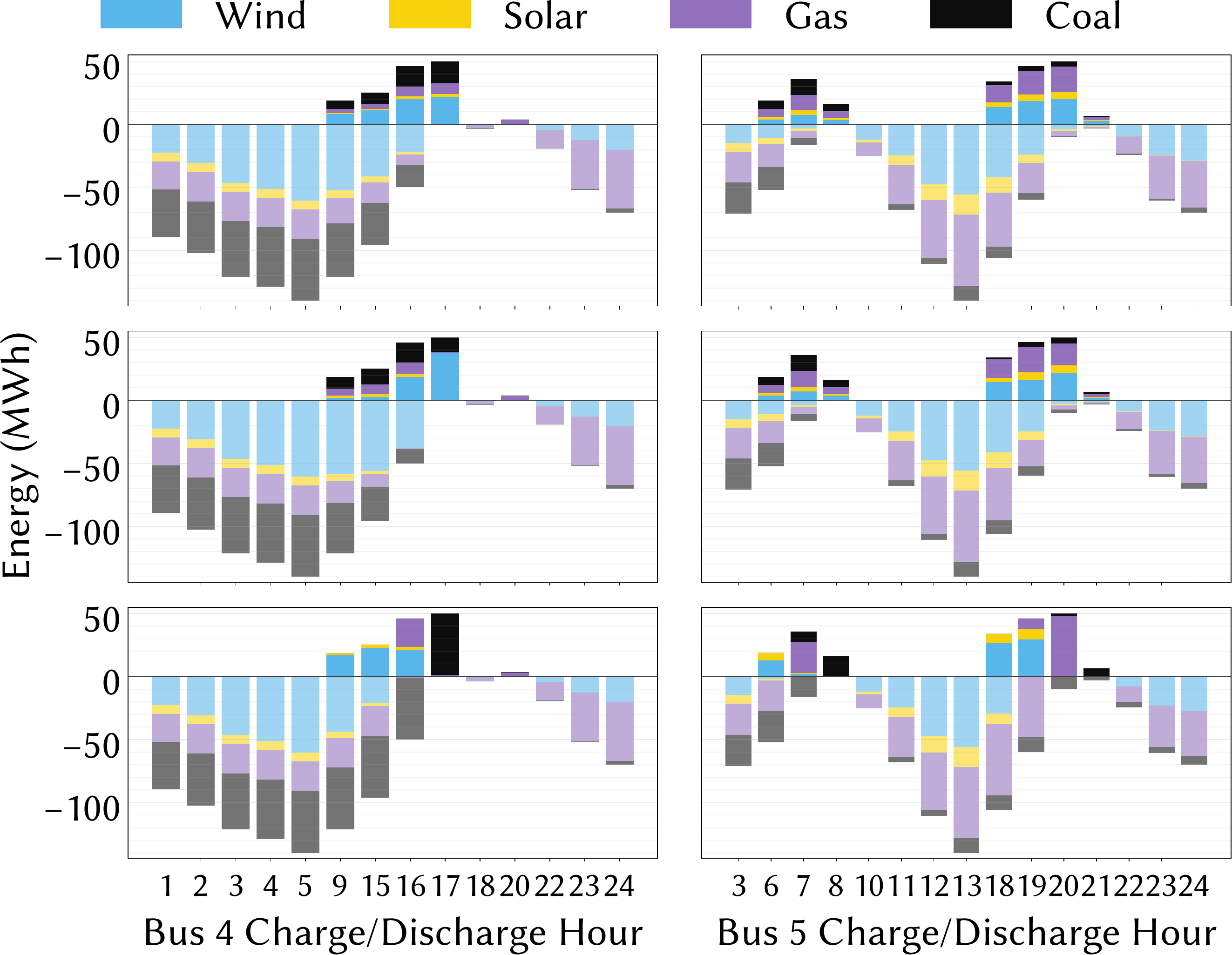}
    \caption{BESS withdrawals (above 0) and remaining inventory (below 0) under local rules: water tank (top), FIFO (middle), and clean first (bottom).}
    \label{fig:s2_inventory_comp_wt_fifo_cf}
\end{figure}

\begin{figure}
    \centering    \includegraphics[width=1.0\linewidth]{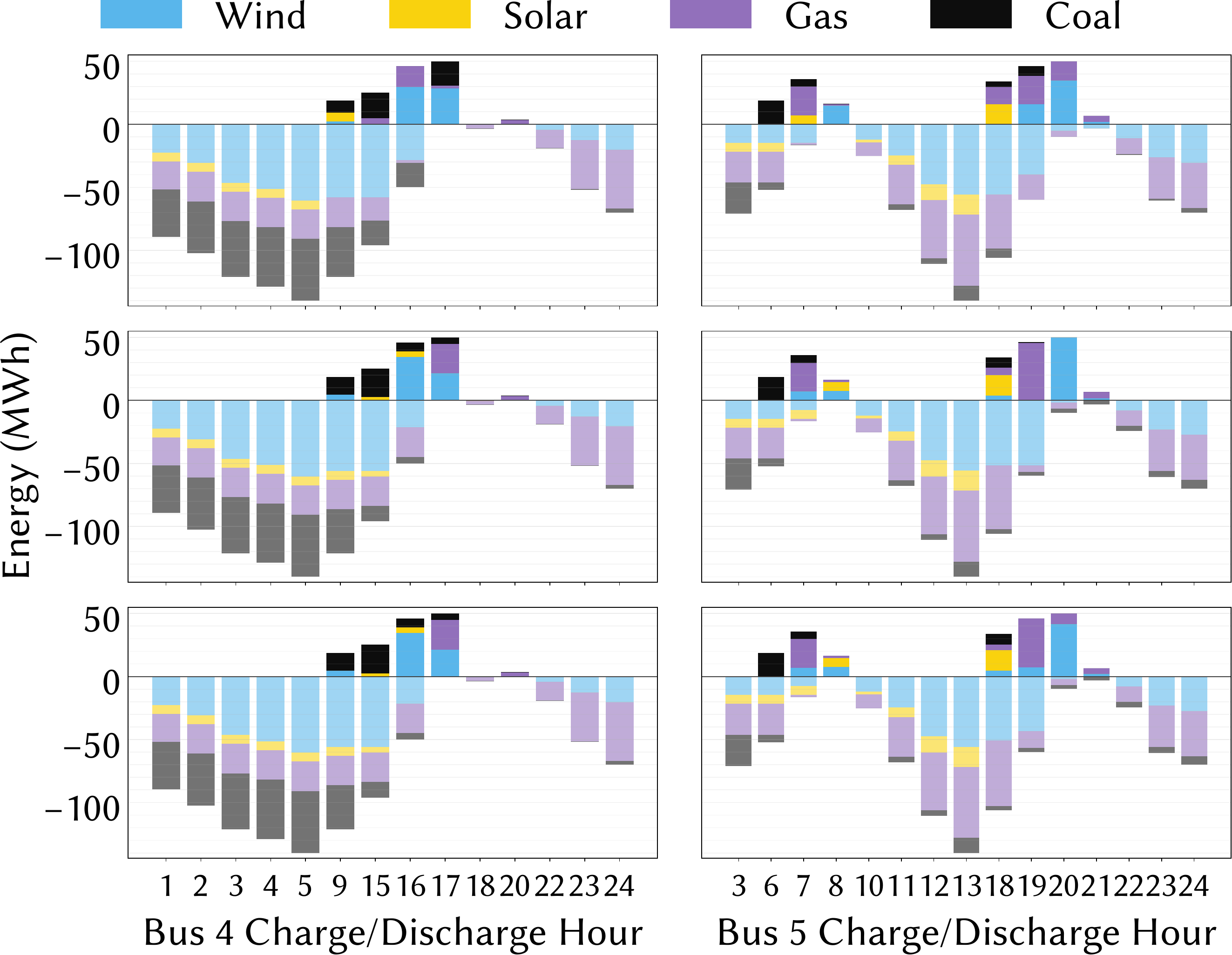}
    \caption{BESS withdrawals (above 0) and remaining inventory (below 0) under system-informed rules: min-dispersion (top), capping (middle), and CCDR (bottom).}
    \label{fig:s2_inventory_comp_disp_cap_CCDR}
\end{figure}

Figs.~\ref{fig:s2_inventory_comp_wt_fifo_cf} and \ref{fig:s2_inventory_comp_disp_cap_CCDR} explain the accomplished NCI differences by taking a closer look at the source composition of BESS withdrawals and the retained inventory. 
In each figure, the bars above zero represent energy withdrawn during an operating interval, i.e., their height corresponds to $p_{b,t}^{b,d\star}$.
The bars below zero represent the positive inventory remaining at the end of the same interval, i.e., their height corresponds to $e_{b,t}^{\star}$.
The figures only show hours during which charging or discharging occurs, i.e., when there is a change in inventory.
Notably, the total withdrawals and stored energy coincide across rules with their generator source compositions differ. 
At bus~$5$, clean first assigns the hour~$6$ withdrawal entirely to wind and solar, but the hour~$8$ withdrawal entirely to coal after depleting the cleaner source inventory.
The system-informed rules reverse this early preference by assigning the hour~$6$ withdrawal to coal and retaining cleaner components for later use. 
At hour~$8$, the bus~$5$ NCI is consequently $0.45\,\text{tCO}_2/\text{MWh}$ under the optimized system-informed rules, compared to  $0.50$ under water tank and $0.55\,\text{tCO}_2/\text{MWh}$ under clean first. 
This example links the higher horizon dispersion of clean first to its sequential use of the available source inventory. The hour~$20$ allocation at bus~$5$ further distinguishes the system-informed rules. 
The wind-attributed portion is $19.91\,\text{MWh}$ under water tank, $21.78\,\text{MWh}$ under FIFO, and $34.71\,\text{MWh}$ under the min-dispersion. The capping  and CCDR retain more wind-attributed energy for this interval and allocate approximately $50.00$ and $41.59\,\text{MWh}$, respectively, to wind. Clean first has no wind-attributed energy remaining for this withdrawal and instead allocates it to gas and coal. The resulting bus~$5$ NCI is $0.41\,\mathrm{tCO_2/MWh}$ under the capping, compared with $0.50$ under water tank and $0.56\,\mathrm{tCO_2/MWh}$ under clean first. Terminal energy alone does not describe the remaining accounting differences. 
At bus~$4$, the inventory is emptied at hour~$20$ and replenished during the common final charging period, yielding the same terminal source composition across system-informed rules. At bus~$5$, the source composition retained after hour~$21$ differs and carries into the terminal inventory. The resulting aggregate terminal deviation is $17.14\,\mathrm{tCO_2}$ under water tank, $17.07\,\mathrm{tCO_2}$ under FIFO, and $16.55\,\mathrm{tCO_2}$ under clean first and all three system-informed rules.

\subsubsection{BESS revenue potential}
Differences in the source composition of BESS withdrawals can lower the NCI attributed to some loads under the same physical dispatch, creating a potential source of revenue for BESS operators. We estimate this revenue assuming that the BESS operator receives $\$1$ per MWh of covered consumption whenever the NCI at the buyer's bus and hour is below the water tank benchmark. In the 6-bus testing system, min-dispersion, capping, and CCDR each qualify 48.96\% of the $2155.92$ MWh covered and yield $\$1,055.62$ in additional gross revenue. Clean first and FIFO yield $\$1,023.10$ and $\$955.50$, respectively. In the 118-bus testing system, clean first qualifies all $20,246.08$ MWh covered and yields $\$20,246.08$. Capping and CCDR each yield $\$7,656.60$, min-dispersion yields $\$7,351.64$, and FIFO yields $\$13,116.06$.

\subsection{Impact of SOC constraints}
\label{ssec:impact_of_SOC_sontraints}

The previous analysis assumed that all BESSs are initialized with a 50\% SOC and are required to terminate at an equal 50\% at the end of the operating horizon.
In this section we analyze the sensitivity of the accounting system-informed rules' performance to the terminal SOC target.
Tables~\ref{tab:6_bus_soc_policy_metrics} and \ref{tab:118_bus_soc_policy_metrics} show the results for the 6 and 118 bus system, respectively. 
We note that results in the ``50\%'' row correspond to the previously discussed results.

First, we observe that the magnitude of the initial-to-terminal SOC difference does not consistently determine the differences between the local rules and system-informed rules.
Generally, however, we observe that larger charging requirements, i.e., when the target SOC is $75$\% or $100$\% reduces the BESSs' ability to achieve the NCI objectives leading to higher dispersion values. 
However, this relationship is not monotonic.
For example, in the $118$-bus system, the range of NCI dispersion values across system-informed rules is smaller at the $50$\% terminal SOC target than at $25$\%. In addition we note that despite the size of the network, comparing the $6$-bus testing system, the $118$-bus system has smaller difference across accounting system-informed rules. This is consistent with the fact that in the $6$-bus testing system, discharge reached all load buses and supplied $7.44\%$ of total daily demand compare with $82$ of the $99$ load buses and $3\%$ for the $118$-bus testing system.

In the $6$-bus system, CCDR yields dispersion values that sit between the min-dispersion and capping system-informed rules, which is expected because this rule balances between the min-dispersion and capping.
In the 100\% target, capping reduces maximum NCI and terminal inventory deviation relative to water tank, but increases dispersion. 
At the same time, CCDR reduces dispersion relative to capping, although its dispersion remains slightly above the water tank value. 
In the $118$-bus system, the benefits of system-informed rules appear in dispersion and terminal inventory consistency, with their relative importance depending on the terminal target. 
When initial and terminal SOC coincide, i.e., in the previous 50\% case, the system-informed rules yield nearly the same dispersion as water tank but substantially smaller terminal inventory deviations. 
\begin{table}[t]
    \centering
    \captionsetup{labelsep=none}
    \footnotesize
    \setlength{\tabcolsep}{0pt}
    \renewcommand{\arraystretch}{1}

        \begin{tabular*}{\columnwidth}
        {@{\extracolsep{\fill}}clrrrrrr@{}}
        \toprule
        SOC & Metric & Water tank & FIFO & Clean first
        & Dispersion & Capping & CCDR \\
        \midrule

        \multirow{2}{*}{0\%}
        & $\text{Disp}^{\text{nci}}$
        & 173.13 & 170.87 & 215.27
        & 147.05 & 150.30 & 148.78 \\
        & $K$
        & 0.83 & 0.83 & 0.84
        & 0.82 & 0.82 & 0.82 \\
        \midrule

        \multirow{4}{*}{25\%}
        & $\text{Disp}^{\text{nci}}$
        & 179.44 & 176.90 & 220.25
        & 153.86 & 156.30 & 154.57 \\
        & $K$
        & 0.83 & 0.83 & 0.84
        & 0.82 & 0.82 & 0.82 \\
        & $\text{Dev}_{i(b)=4}^{\text{nci}}$
        & 5.87 & 5.87 & 5.87
        & 5.87 & 5.87 & 5.87 \\
        & $\text{Dev}_{i(b)=5}^{\text{nci}}$
        & 2.63 & 2.56 & 2.04
        & 2.04 & 2.04 & 2.04 \\
        \midrule

        \multirow{4}{*}{\textbf{50\%}}
        & $\text{Disp}^{\text{nci}}$
        & 180.19 & 177.66 & 221.01
        & 154.61 & 157.06 & 155.33 \\
        & $K$
        & 0.83 & 0.83 & 0.84
        & 0.82 & 0.82 & 0.82 \\
        & $\text{Dev}_{i(b)=4}^{\text{nci}}$
        & 11.49 & 11.49 & 11.49
        & 11.49 & 11.49 & 11.49 \\
        & $\text{Dev}_{i(b)=5}^{\text{nci}}$
        & 5.65 & 5.58 & 5.06
        & 5.06 & 5.06 & 5.06 \\
        \midrule

        \multirow{4}{*}{75\%}
        & $\text{Disp}^{\text{nci}}$
        & 177.63 & 181.01 & 211.40
        & 152.54 & 158.04 & 155.11 \\
        & $K$
        & 0.83 & 0.82 & 0.83
        & 0.83 & 0.82 & 0.82 \\
        & $\text{Dev}_{i(b)=4}^{\text{nci}}$
        & 19.40 & 19.40 & 19.40
        & 19.40 & 19.40 & 19.40 \\
        & $\text{Dev}_{i(b)=5}^{\text{nci}}$
        & 8.48 & 8.10 & 8.18
        & 5.06 & 5.06 & 5.06 \\
        \midrule

        \multirow{4}{*}{100\%}
        & $\text{Disp}^{\text{nci}}$
        & 173.08 & 180.52 & 197.58
        & 158.64 & 170.01 & 161.42 \\
        & $K$
        & 0.83 & 0.83 & 0.83
        & 0.84 & 0.82 & 0.83 \\
        & $\text{Dev}_{i(b)=4}^{\text{nci}}$
        & 15.73 & 12.65 & 12.33
        & 12.33 & 12.33 & 12.33 \\
        & $\text{Dev}_{i(b)=5}^{\text{nci}}$
        & 10.56 & 9.67 & 15.90
        & 3.33 & 4.17 & 3.33 \\
        \bottomrule
    \end{tabular*}
    \caption{: $6$-bus rule comparison. SOC denotes the terminal SOC target for all BESS units. Both BESS units have an initial SOC of $50$\%. $\text{Disp}^{\text{nci}}$ and $\text{Dev}_{i(b)}^{\text{nci}}$ are expressed in $\text{tCO}_{2}$; $K$ is expressed in $\text{tCO}_{2}/\text{MWh}$.
    }
    \label{tab:6_bus_soc_policy_metrics}
\end{table}

\begin{table}[t]
\centering
\captionsetup{labelsep=none}
\footnotesize
\setlength{\tabcolsep}{0pt}
\renewcommand{\arraystretch}{1}

\begin{tabular*}{\columnwidth}
    {@{\extracolsep{\fill}}clrrrrrr@{}}
    \toprule
    SOC & Metric & Water tank & FIFO & Clean first
    & Dispersion & Capping & CCDR \\
    \midrule

    \multirow{3}{*}{0\%}
    & $\text{Disp}^{\text{nci}}$
    & 491.41 & 491.41 & 516.63
    & 438.10 & 438.42 & 438.19 \\
    & $K$
    & 0.75 & 0.75 & 0.75
    & 0.75 & 0.75 & 0.75 \\
    & $\text{Dev}^{\text{nci}}$
    & 0.00 & 0.00 & 24.19
    & 0.00 & 0.00 & 0.00 \\
    \midrule

    \multirow{3}{*}{25\%}
    & $\text{Disp}^{\text{nci}}$
    & 563.57 & 563.62 & 565.03
    & 533.63 & 533.63 & 533.63 \\
    & $K$
    & 0.74 & 0.74 & 0.74
    & 0.74 & 0.74 & 0.74 \\
    & $\text{Dev}^{\text{nci}}$
    & 0.29 & 0.35 & 12.84
    & 0.00 & 0.00 & 0.00 \\
    \midrule

    \multirow{3}{*}{\textbf{50\%}}
    & $\text{Disp}^{\text{nci}}$
    & 634.86 & 634.02 & 626.73
    & 636.87 & 636.87 & 636.87 \\
    & $K$
    & 0.78 & 0.78 & 0.78
    & 0.78 & 0.78 & 0.78 \\
    & $\text{Dev}^{\text{nci}}$
    & 17.38 & 21.24 & 34.97
    & 1.59 & 1.59 & 1.59 \\
    \midrule

    \multirow{3}{*}{75\%}
    & $\text{Disp}^{\text{nci}}$
    & 611.28 & 614.78 & 638.26
    & 640.64 & 640.64 & 640.64 \\
    & $K$
    & 0.76 & 0.76 & 0.76
    & 0.76 & 0.76 & 0.76 \\
    & $\text{Dev}^{\text{nci}}$
    & 29.68 & 33.89 & 41.74
    & 8.18 & 8.18 & 8.18 \\
    \midrule

    \multirow{3}{*}{100\%}
    & $\text{Disp}^{\text{nci}}$
    & 623.32 & 620.00 & 613.25
    & 649.60 & 649.60 & 649.60 \\
    & $K$
    & 0.82 & 0.82 & 0.82
    & 0.82 & 0.82 & 0.82 \\
    & $\text{Dev}^{\text{nci}}$
    & 49.08 & 54.80 & 60.81
    & 27.31 & 27.31 & 27.31 \\
    \bottomrule
\end{tabular*}
    \caption{: $118$-bus rule comparison. SOC denotes the terminal SOC target for all BESS units. All BESS units have an initial SOC of $50$\%. $\text{Dev}^{\text{nci}}$ denotes the mean of $\text{Dev}_{i(b)}^{\text{nci}}$ over all active BESS units and $\text{Dev}^{\text{nci}}$ are expressed in $\text{tCO}_{2}$. 
    }
    \label{tab:118_bus_soc_policy_metrics}
\end{table}

\subsection{Additional Sensitivity Analyses}

To further study the impact of various parametrizations on our results, we also examined sensitivity to the terminal inventory penalty weight $\lambda$, BESS placement, the operating horizon, and renewable penetration.
We provide additional details on these analyses in Appendix~\ref{ax:sensitivity_analyses}. In summary our experiments showed the following:
\begin{itemize}[leftmargin=*]
    \item Increasing the deviation penalty decreases BESS flexibility in the optimized rules to achieve their objectives while, at the same time, reducing the resulting deviation from the target. See Fig.~\ref{fig:penalty_sensitivity_soc_50} in the Appendix.

    \item BESS placement affects the outcomes of the rules by altering how charging and discharging influence power flows to load buses and, consequently, their NCIs. However, the overall effects of the rules remain qualitatively similar. See Fig.~\ref{fig:bess_placement_118_soc50} in the Appendix.

    \item With a longer operating horizon, the dispatch has more opportunity to utilize cheaper and lower-carbon renewable resources which reduces NCI dispersion and terminal BESS carbon inventory over all rules. See Fig.~\ref{fig:multiday_soc50} in the Appendix.

    \item Increasing the renewable share increases dispersion due to lower local emissions at buses with renewable generation but supports BESS in achieving their terminal carbon inventory targets. See Fig.~\ref{fig:renewable_penetration_soc50} in the Appendix.

\end{itemize}

\section{Conclusion}\label{sec:conclusion}
This paper developed a source-tracked carbon accounting model for BESS that connects stored source inventories, discharge allocations, and network carbon flows. The model separates physical operation from accounting decisions, allowing alternative withdrawal system-informed rules to be evaluated under identical generation dispatch, line flows, and BESS operating schedules. Within this setting, the water tank, FIFO, and clean first provide fixed comparisons while system-informed rules address spatial dispersion, maximum NCI, and dispersion under a prescribed intensity ceiling. We perform numerical studies on a $6$-bus and a $118$-bus test system. 
Our experiments demonstrate that withdrawal allocation changes local  carbon intensity without changing physical operation. 

The focus of this work was to establish and analyze actively managed BESS carbon inventory. 
We expect, as discussed in the introduction, that such an approach can be a profit stream for BESS to provide ``carbon services'' to either the system or individual loads via bilateral contracts or contribute to clean energy certificates. 
A detailed study and analysis of this option is subject to future work. 

\bibliographystyle{ACM-Reference-Format}
\bibliography{ref}

\section*{AI Disclosure}

For the preparation of this work, the authors used generative AI tools to support some coding implementation grammar and spelling.
After any AI use, the authors reviewed and edited the content and take full responsibility for the the article. No reasoning or results analysis was done by AI and no AI has been used on the references.

\appendix

\section{Nomenclature} \label{sec:nomenclature}

\noindent \textit{A. Abbreviations and superscripts}
\begin{ldescription}{$\rm{Pr}_{0}
(t)/\rm{Pr}_{i}^{\diamond}(t)$}
\setlength{\itemsep}{0pt}
    \item [$\text{B}$] BESS.
    \item [$\text{B,c}$] BESS charging.
    \item [$\text{B,d}$] BESS discharging.
    \item [$\text{CCDR}$] Cap-constrained dispersion rule.
    \item [$\text{G}$] Generator.
    \item [$\text{FIFO}$] First in first out.
    \item [$\text{NCI}$] Nodal carbon intensity.
    \item [$\star$] As a superscript, it associates with the optimal solution of Stage $1$ DCOPF, i.e, for a DCOPF decision variable, it denotes its optimized value.
\end{ldescription}

\noindent \textit{B. Sets and Indices}
\begin{ldescription}{$\rm{Pr}_{0}
(t)/\rm{Pr}_{i}^{\diamond}(t)$}
\setlength{\itemsep}{0pt}
    \item [$\mathcal{B}$] Set of BESS units, indexed by b.
    \item [$\mathcal{B}_{i}$] Set of BESS units connected to node $i$.
    \item [$\mathcal{G}$] Set of generators, indexed by g.
    \item [$\mathcal{G}_{i}$] Set of generators connected to node $i$.
    \item [$\mathcal{L}$] Set of lines, indexed by $\ell$. $\ell=\{i, j\}$ denotes the undirected line connecting node $i$ and $j$; $\ell=(i, j)$ denotes the directed line from node $i$ to $j$.
    \item [$\mathcal{L}_{i,t}^{+}$ ($\mathcal{L}_{i,t}^{-}$)] set of lines to which node $i$ is the origin (destination)
    \item [$\mathcal{N}$] Set of nodes, indexed by i,j. Index $r$ denotes the reference node.
    \item [$\mathcal{N}_{i,t}^{\text{out}}$($\mathcal{N}_{i,t}^{\text{in}}$)] Set of nodes receiving power from node $i$ (sending power to node $i$).
    \item [$\mathcal{T}$] Operating interval set, $\mathcal{T}=\{1,\cdots,T\}$, indexed by $t$.
\end{ldescription}

\noindent \textit{C. DCOPF variables}
\begin{ldescription}{$\rm{Pr}_{0}
(t)/\rm{Pr}_{i}^{\diamond}(t)$}
\setlength{\itemsep}{1pt}
    \item [$e_{b,t}$] Internal energy in BESS $b$ at the end of operating interval $t$.
    \item [$f_{l,t}$] Signed power flow.
    \item [$p^{\text{B,c}}_{b,t}$/$p^{\text{B,d}}_{b,t}$] BESS charging/discharging power.
    \item [$p^{\text{G}}_{g,t}$] Power output from generator.
    \item [$u_{b,t}$] BESS operating mode indicator: $u_{b,t}=1$ permits charging and $u_{b,t}=0$ permits discharging.
    \item [$\theta_{i,t}$] Voltage angle.
\end{ldescription}

\noindent \textit{D. DCOPF parameters}
\begin{ldescription}{$\rm{Pr}_{0}
(t)/\rm{Pr}_{i}^{\diamond}(t)$}
\setlength{\itemsep}{1pt}
    \item [$B_{\ell}$] Susceptance.
    \item [$c_{g}^{\text{G}}$/$c_{b}^{\text{B,c}}$/$c_{b}^{\text{B,d}}$] Generation/BESS charging/BESS discharging cost
    \item [$d_{i, t}$] Demand 
    \item [$e_{b,0}$] Prescribed initial BESS energy.
    \item [$e_{b,T}^{\text{tar}}$] Target BESS energy at the end of operating horizon.
    \item [$e_{b,g,T}^{\text{tar}}$] Target BESS energy attributed to generator $g$ at the end of operating horizon.
    \item [$E_{b}^{\diamond}$] BESS energy limit, $\diamond\in\{\min, \max\}$.
    \item [$F_{\ell}$] Symmetric power limit of line $\ell$, where $F_{\ell}>0$. 
    \item [$P^{\text{B,c}}_{b}$/$P^{\text{B,d}}_{b}$] Maximum BESS charging/discharging power.
    \item [$P_{g}^{\text{G},\diamond}$] Generator output limit, $\diamond\in\{\min,\max\}$
    \item [$\eta_{b}^{\text{B,c}}$/$\eta_{b}^{\text{B,d}}$] BESS charging/discharging efficiency coefficients with domain $(0,1]$.
    \item [$\Delta P_{g}^{\text{G}}$] Generator ramp limit per operating interval.
    \item [$\Delta t$] Duration of operating interval.
\end{ldescription}

\noindent \textit{E. C-OPF variables}
\begin{ldescription}{$\rm{Pr}_{0}
(t)/\rm{Pr}_{i}^{\diamond}(t)$}
\setlength{\itemsep}{1pt}
    \item [$a_{b,\tau,g,t}$] Energy withdrawn from BESS $b$ during time interval $t$, attributed to generator $g$, and originating from the inventory-origin operating interval $\tau$, $\tau\in\{0,\cdots,t-1\}$. $\tau=0$ identifies pre-horizon initial inventory and $\tau\in\{1,\cdots,t-1\}$ identifies inventory charged during operating interval $\tau$.
    \item [$a_{b,g,t}^{\text{agg}}$] Total energy withdrawn from BESS and attributed to generator $g$ during the operating interval $t$, aggregated over the inventory-origin indices consisting of the pre-horizon label and in-horizon indices $\{0,\cdots,t-1\}$.
    \item [$K$] Uniform upper bound on NCI under Capping.
    \item [$w_{i,t}$] NCI.
    \item [$\delta_{i,t}^{\text{car}}$] Absolute value of the difference between general mean NCI ($\mu_t$) and the node $i$'s NCI.
    \item [$\delta_{b,g}^{\text{inv}}$] Absolute value of the weighted difference between generator-source tracked BESS actual terminal inventory and the targeted generator-source tracked inventory
    \item [$\Lambda_{b,0,g,t}$] Internal stored energy in BESS $b$, attributed to generator $g$, originating from the pre-horizon initial inventory, and available at the end of the operating interval $t$.
    \item [$\Lambda_{b,\tau,g,t}$] Internal stored energy in BESS $b$, attributed to generator $g$, originating from the inventory-origin operating interval $\tau$, and available at the end of the operating interval $t$, $\tau\in\{1,\cdots,t\}$.
    \item [$\Lambda_{b,g,t}^{\text{agg}}$] Total inventory in BESS $b$ attributed to generator $g$ at the end of the operating interval $t$, aggregated over the inventory-origin indices consisting of the pre-horizon label and all in-horizon indices, i.e. $\{0,\cdots,t\}$
    \item [$\mu_t$] System wide demand-weighted mean NCI.
    \item [$\pi_{g,i,t}$] Share of the power inflow/outflow mixture attributed to generator $g$.
\end{ldescription}

\noindent \textit{F. C-OPF parameters}
\begin{ldescription}{$\rm{Pr}_{0}
(t)/\rm{Pr}_{i}^{\diamond}(t)$}
\setlength{\itemsep}{1pt}
    \item [$\bar K_{\text{CCDR}}$] Prescribed NCI cap for CCDR.
    \item [$\Lambda_{b,g}^{\text{init}}$] Initial BESS inventory attributed to generator $g$. $\Lambda_{b,g}^{\text{init}}=\Lambda_{b,0,g,0}$.
    \item [$w^{\text{G}}_{g}$] Fixed carbon emission factor for each generator.
    \item [$\lambda_{K}^{\text{nci}}$] Penalty weight for the NCI capping.
    \item [$\lambda_{\delta}^{\text{nci}}$] Penalty weight for the NCI dispersion.
    \item [$\lambda_{\delta}^{\text{inv}}$] Penalty weight for terminal inconsistency in the generator tracked BESS inventory.
\end{ldescription}

\noindent \textit{G. Derived quantities}
\begin{ldescription}{$\rm{Pr}_{0}
(t)/\rm{Pr}_{i}^{\diamond}(t)$}
\setlength{\itemsep}{1pt}
    \item [$\text{Disp}_{t}^{\text{nci}}$] Demand-weighted sum of the absolute deviations of NCI from the system wide demand-weighted mean NCI ($\mu_{t}$). $\text{Disp}^{\text{nci}}=\sum_{t\in\mathcal{T}}\text{Disp}_{t}^{\text{nci}}$.
    \item [$\text{Dev}_{i(b)}^{\text{nci}}$] Carbon-weighted sum of absolute deviation of the terminal source-tracked inventories of BESS $b$ at bus $i(b)$ from prescribed source-tracked terminal targets. $\text{Dev}^{\text{nci}}=\sum_{b\in\mathcal{B}}\text{Dev}_{i(b)}^{\text{nci}}$
\end{ldescription}

\section{Existence, uniqueness, and bounds of $\pi_{g,i,t}$}\label{app:pi}
We remind ourselves that in this proof, the only variables in Eq.~\eqref{eq:pi_flow_balance} are $\pi_{g,i,t}$ $\forall g\in\mathcal{G}, i\in\mathcal{N}, t\in\mathcal{T}$. For each fixed generator $g$ and interval $t$, the balance equation \eqref{eq:pi_flow_balance} at bus $i$ involves the local share $\pi_{g,i,t}$ and the upstream shares $\pi_{g,j,t}$, $j\in\mathcal{N}_{i,t}^{\text{in}}$, with no shares associated with another generator or interval. The equations over bus $i$, $\forall i\in\mathcal{N}$ form a linear system in $\left(\pi_{g,i,t}\right)_{i\in\mathcal{N}}$. In this proof, we choose arbitrary $g\in\mathcal{G}$ and use the superscript $(g)$ to identify the generator. We suppress the time indices $t$ and collect the source shares
\begin{equation*}
    \mathbf{\pi}^{(g)}=\left(\pi_{g,i,t}\right)_{i\in\mathcal{N}}.
\end{equation*}
Let $n=|\mathcal{N}|$ and let $\mathbf{1}\in\mathbb{R}^{n}$ denote the all-ones vector. All vector and matrix inequalities throughout his proof are understood entry-wise. For ease of notation, we define the shorthands 
\begin{align*}
    \alpha_i &= d_{i}+\sum_{b\in\mathcal{B}_i}p_{b}^{\text{B,c}\star}+\sum_{j\in\mathcal{N}_{i}^{\text{out}}}\tilde{f}_{\ell=(i,j)}^{\star}, \\
    \beta_{i}^{(g)} &= \mathbf{1}_{g\in\mathcal{G}_{i}}p_{g}^{\text{G}\star} + \sum_{b\in\mathcal{B}_i}\frac{\eta_{b}^{\text{B,d}}a_{b,g}^{\text{agg}}}{\Delta t},
\end{align*}
where $\alpha_i$ is the total nodal power outflow and $\beta_i$ is the power injection attributed to the fixed generator $g$. We note that $\alpha_i > 0$ and $\beta_i^{(g)} \geq 0$, $\forall i\in\mathcal{N}$ by definition. 

We define 
\begin{equation*}
    \mathbf{X} = \text{diag}\left( (\alpha_i)_{i\in\mathcal{N}} \right)\in\mathbb{R}^{n\times n} \text{ and } \mathbf{Y} = (\beta_i)_{i\in\mathcal{N}}\in\mathbb{R}^{n},
\end{equation*}
and further define the incoming flow matrix $\mathbf{Z}\in\mathbb{R}^{n\times n}$ as
\begin{equation*}
    \mathbf{Z}_{ij} = 
        \begin{cases}
            \tilde{f}_{\ell=(j,i)}^{\star}, 
            & \text{if } i\neq j, j\in\mathcal{N}_{i}^{\text{in}}
            \\
            0,
            & \text{otherwise}. 
        \end{cases}
\end{equation*}
We note that $\mathbf{Z}$ is a square matrix with zero diagonal entries and non-negative off-diagonal entries. We rewrite Eq.~\eqref{eq:pi_flow_balance} to
\begin{equation*}
    \mathbf{X}\mathbf{\pi}^{(g)} = \mathbf{Y}^{(g)}+\mathbf{Z}\mathbf{\pi}^{(g)}.
\end{equation*}
Equivalently,
\begin{equation*}
    \mathbf{W}\mathbf{\pi}^{(g)} = \mathbf{Y}^{(g)}, \quad \mathbf{W}=\mathbf{X}-\mathbf{Z}.
\end{equation*}
The source-tracked withdrawals satisfy for $b\in\mathcal{B}$
\begin{equation*}
    \sum_{h\in\mathcal{G}}a_{b,g}^{\text{agg}}=\frac{p_b^{\text{B,d}\star}\Delta t}{\eta_b^{\text{B,d}}}.
\end{equation*}
Thus
\begin{equation*}
    \sum_{h\in\mathcal{G}}\beta_i^{(h)} = \sum_{h\in\mathcal{G}_i}p_{h}^{\text{G}\star} + \sum_{b\in\mathcal{B}_i}p_{b}^{\text{B,d}\star}
\end{equation*}
By the assumed existence of positive local generation or BESS discharge during the fixed interval, the set
\begin{equation*}
    \mathcal{J} = \left\{i\in\mathcal{N}:\sum_{h\in\mathcal{G}_i}p_{h}^{\text{G}\star} + \sum_{b\in\mathcal{B}_i}p_{b}^{\text{B,d}\star} > 0 \right\} 
\end{equation*}
is nonempty. By nodal power balance, $\mathcal{J}$ is precisely the set of strictly diagonally dominant row of $\mathbf{W}=(\mathbf{X}-\mathbf{Z})$, corresponding to the definition in Eq.~$(6)$ in \cite{chen2024carbon}, with BESS discharge included among the local power injections. For every node $i\notin\mathcal{J}$, the reachability hypothesis provides a finite directed path of strictly positive power flow from some bus $j\in\mathcal{J}$ to bus $i$, i.e., a bus with neither positive local generation nor BESS discharge can receive power originating from a generator or discharging BESS elsewhere in the network. Tracing this path upstream gives a sequence of non-zero off-diagonal entries of $\mathbf{W}$ connecting row $i$ to a strictly diagonally dominant row. This verifies the matrix criterion used in Theorem~$1$ in \cite{chen2024carbon}. Consequently, $\mathbf{W}$ is a non-singular $M$-matrix, which has an entry wise non-negative inverse \cite{chen2024carbon, shivakumar1974sufficient, berman1994nonnegative_4}. For every $g\in\mathcal{G}$, Eq.~\eqref{eq:pi_flow_balance} has a unique solution
\begin{equation*}
    \mathbf{\pi}^{(g)} = \mathbf{W}^{-1}\mathbf{Y}^{(g)},
\end{equation*}
and it is bounded due to $\mathbf{W}^{-1}$ is bounded and $\mathbf{Y}^{(g)}$ is a coefficient. However, there is no universal upper bound that applies to the $\mathbf{W}^{-1}$ \cite{shivakumar1996two}. The numerical lower bound of $\mathbf{\pi}^{(g)}$ follows from the non-negativity of $\mathbf{W}^{-1}$ and $\mathbf{Y}^{(g)}$
while
\begin{align*}
    1 - \mathbf{\pi}^{(g)} &= \mathbf{W}^{-1}\left(\mathbf{W}\mathbf{1}-\mathbf{Y}^{(g)}\right) \\
    &= \mathbf{W}^{-1}\sum_{h\in\mathcal{G},h\neq g}\mathbf{Y}^{(h)} \geq 0.
\end{align*}
Therefore $\mathbf{0}\leq\mathbf{\pi}^{(g)}\leq \mathbf{1}$. \qed

\section{Additional Sensitivity Analyses}
\label{ax:sensitivity_analyses}

\begin{figure}
    \centering    \includegraphics[width=\linewidth]{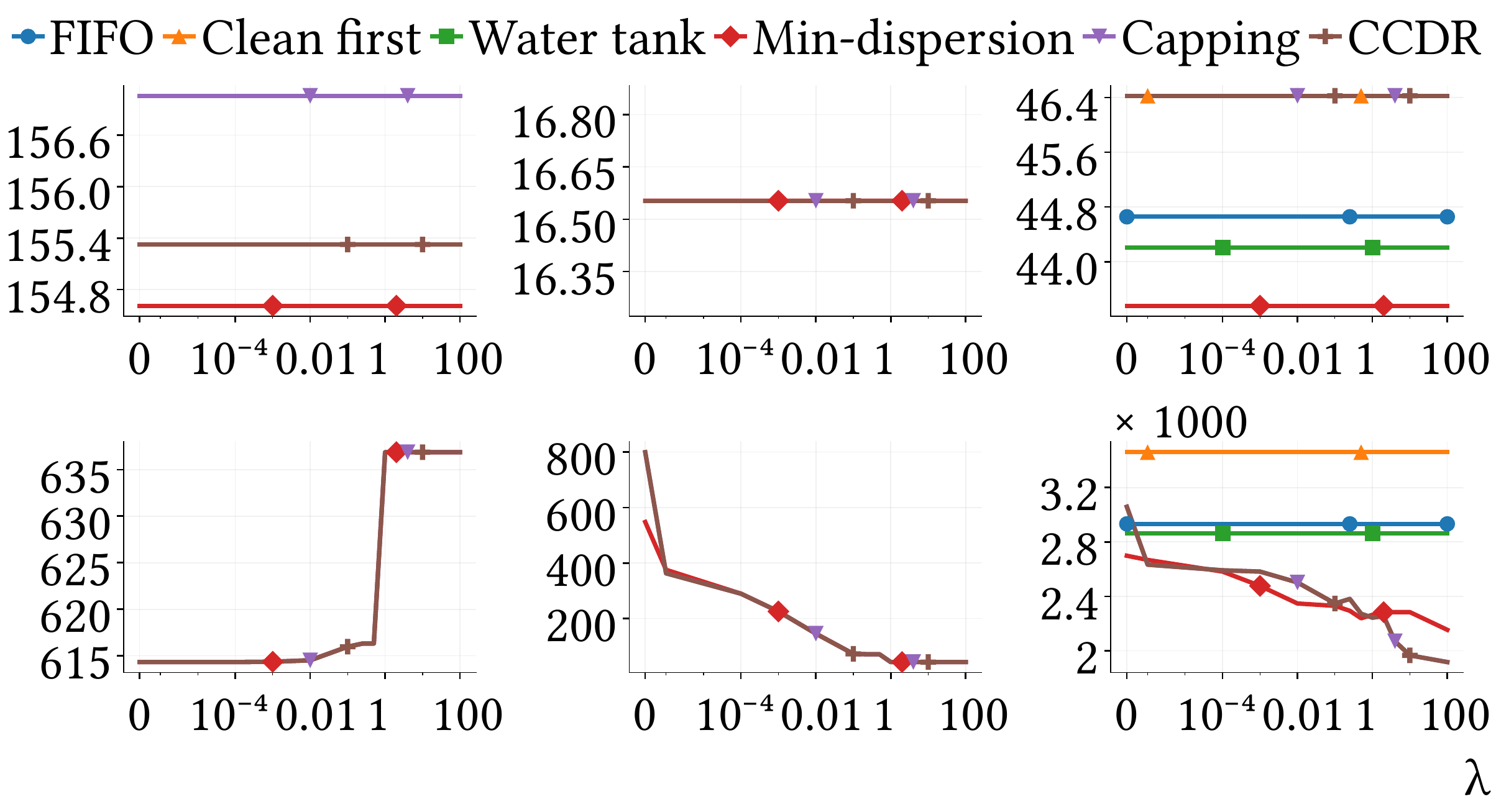}
    \caption{Sensitivity to the terminal inventory penalty weight $\lambda$ at $50\%$ terminal SOC. The top row shows the $6$-bus test system and the bottom row shows the $118$-bus test system. 
    From left to right, the subplots show $\text{Disp}^{\text{nci}}$, $\text{Dev}^{\text{nci}}$, and total carbon remaining in storage in  $\text{tCO}_2$.}
    \label{fig:penalty_sensitivity_soc_50}
\end{figure}

\textit{Terminal inventory penalty:} 
We varied the terminal inventory penalty weight $\lambda$ over $13$ values from $0$ to $100$ at $50\%$ terminal SOC in both systems, resolving the optimized accounting models while holding physical dispatch fixed. Fig.~\ref{fig:penalty_sensitivity_soc_50} shows that, for the min-dispersion, increasing $\lambda$ makes terminal inventory deviation non-increasing and NCI dispersion non-decreasing. The fixed accounting rules remain unchanged because their withdrawals are independent of the penalty weight.

\begin{figure}
    \centering
    \includegraphics[width=\linewidth]{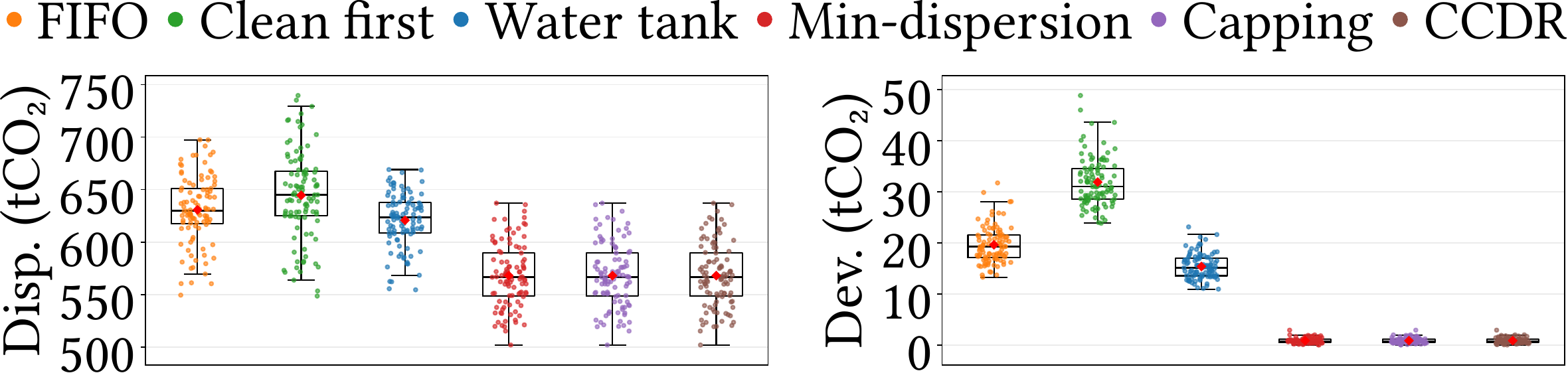}
    \caption{BESS-placement sensitivity in the $118$-bus system at $50\%$ initial and terminal usable SOC across $100$ random layouts. Left: $24$-hour demand-weighted NCI dispersion over buses $\{45,46,59\}$. Right: mean positive terminal source-inventory deviation per active BESS. 
    }
    \label{fig:bess_placement_118_soc50}
\end{figure}

\textit{BESS placement:}
We generated $100$ random layouts placing $39$ BESS units among $64$ eligible sites in the $118$-bus system while retaining their capacities, operating parameters, and initial source compositions. For each layout, we recomputed economic dispatch at $50\%$ initial and terminal SOC and evaluated all system-informed rules. Both metrics vary with placement, but the system-informed rules achieve lower mean dispersion and terminal inventory deviation than the fixed rules across the sampled layouts (Fig.~\ref{fig:bess_placement_118_soc50}).

\begin{figure}
    \centering
    \includegraphics[width=\linewidth]{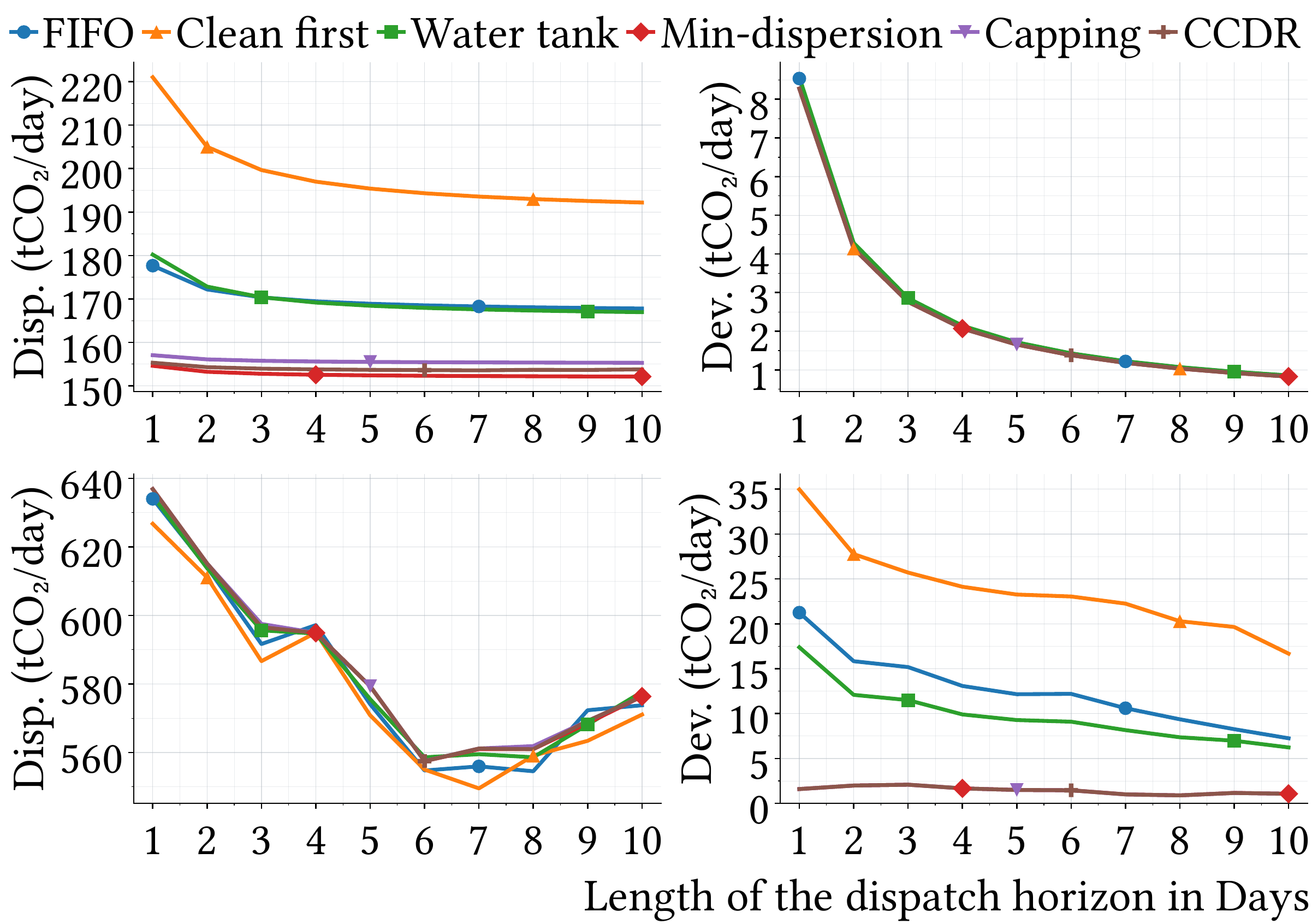}
    \caption{
    The top and bottom rows show the $6$-bus and $118$-bus systems, respectively, at various lengths of the dispatch horizon.
    Left: total NCI dispersion per day. Right: endpoint mean positive terminal source-inventory deviation per day.
    }
    \label{fig:multiday_soc50}
\end{figure}

\begin{figure}
    \centering
    \includegraphics[width=\linewidth]{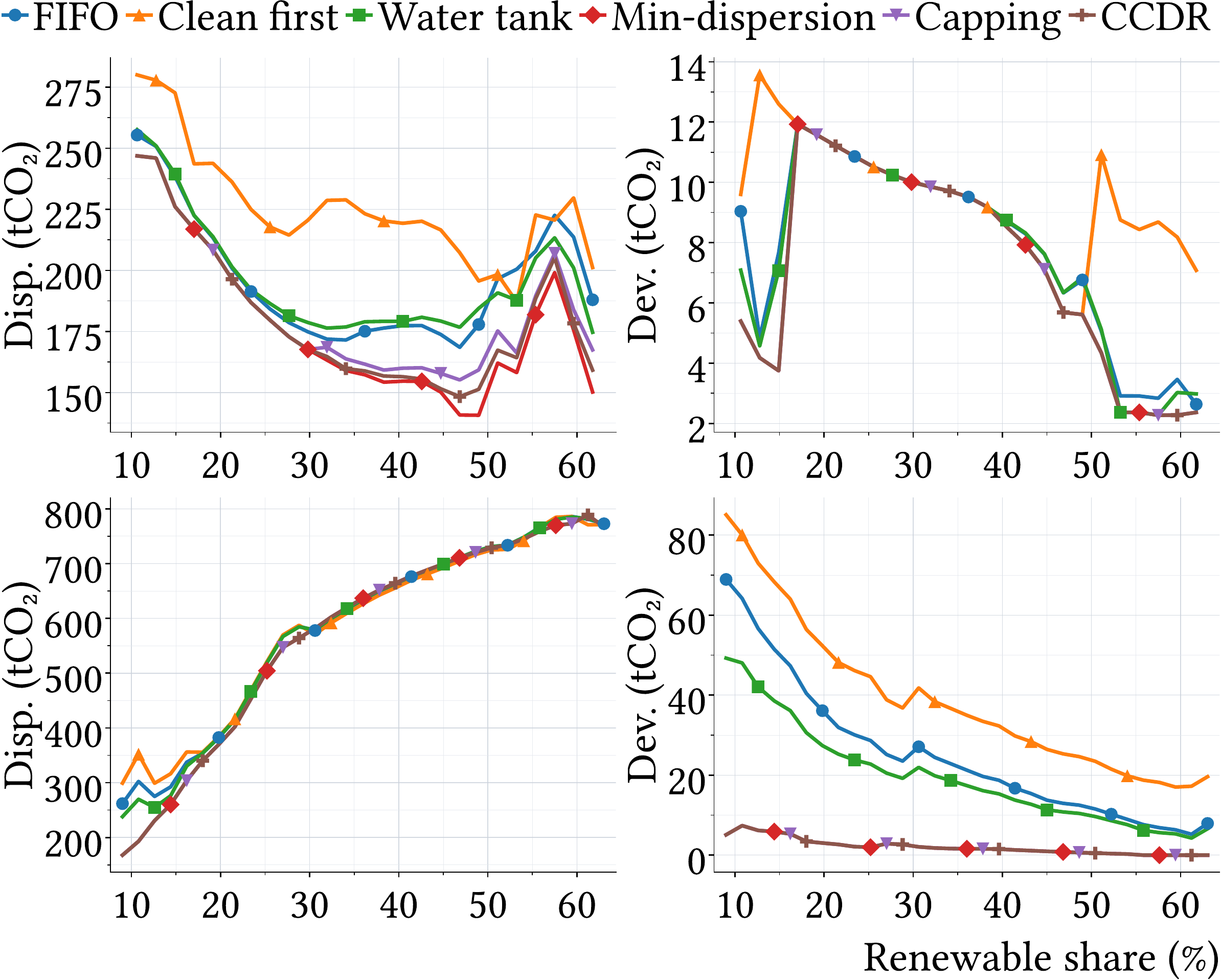}
    \caption{Renewable-penetration sensitivity at $50\%$ initial and terminal SOC. The top and bottom rows show the $6$-bus and $118$-bus systems, respectively; left and right columns show NCI dispersion and mean positive terminal source-inventory deviation. 
    Renewable share is computed as a percentage of consumer demand. 
    }
    \label{fig:renewable_penetration_soc50}
\end{figure}

\textit{Dispatch horizon:}
We repeated the original daily demand and renewable-availability profiles over continuous $1$ to $10$-day horizons and jointly optimized dispatch, carrying energy and source inventories across days with $50\%$ initial SOC and a $50\%$ terminal SOC constraint imposed only at the final hour. We note that under CCDR, dispersion per day is lower over ten days than over one day in both systems, although its variation with horizon length is non-monotonic (Fig.~\ref{fig:multiday_soc50}). 

\textit{Renewable penetration:}
We jointly scaled wind and solar availability, capped their combined hourly availability at consumer demand, and recomputed economic dispatch for each scenario at $50\%$ initial and terminal SOC in both systems. Renewable penetration was measured as dispatched renewable energy divided by consumer demand. Higher penetration generally reduces NCI dispersion in the $6$-bus system, with local reversals, but increases it in the $118$-bus system (Fig.~\ref{fig:renewable_penetration_soc50}). In the $118$-bus system, dispersion differences between system-informed rules narrow and terminal inventory deviation generally decreases, whereas terminal deviation varies non-monotonically in the $6$-bus system.

\end{document}